\documentclass[reqno, 11pt]{amsart}

\usepackage[margin=1in]{geometry}
\usepackage{bbm, euscript, enumitem, helvet, stmaryrd}
\usepackage{amsmath, amssymb, amsfonts, amsthm, thmtools, mathrsfs, esint}
\usepackage{comment}
\usepackage{graphicx}
\usepackage{multirow}
\usepackage{hhline}
\usepackage{caption} 
\usepackage{float}

\usepackage[dvipsnames]{xcolor}
 
\usepackage{url}
\usepackage[hidelinks]{hyperref}
\usepackage{relsize}

\usepackage{tikz}
\usetikzlibrary{arrows.meta, positioning, decorations.markings, 3d, decorations.pathmorphing, fadings, backgrounds,decorations.pathreplacing}
\usepackage{tikz-cd}
\usepackage{pgfplots}
\usepgfplotslibrary{groupplots}
\pgfplotsset{compat=1.18}
\usepackage{tikz-3dplot}

\usepackage[style=numeric,maxbibnames=99]{biblatex}
\newtheorem{mainthm}{Theorem}

\newtheorem{theorem}{Theorem}[section]
\newtheorem{lemma}[theorem]{Lemma}
\newtheorem{prop}[theorem]{Proposition}
\newtheorem{cor}[theorem]{Corollary}
\newtheorem{con}[theorem]{Conjecture}
\newtheorem{remark}[theorem]{Remark}

\theoremstyle{definition}
\newtheorem{definition}[theorem]{Definition}

\newtheoremstyle{break}
  {\topsep}{\topsep}%
  {\itshape}{}%
  {\bfseries}{}%
  {\newline}{}%
\theoremstyle{break}

\author{Demetre Kazaras}
\address[Demetre Kazaras]{Michigan State University, 619 Red Cedar Rd, East Lansing, MI 48824, USA}
\email{\href{mailto:kazarasd@msu.edu}{kazarasd@msu.edu}}

\author{Paul Sweeney Jr.}
\address[Paul Sweeney Jr.]{Michigan State University, 619 Red Cedar Rd, East Lansing, MI 48824, USA}
\email{\href{mailto:sween245@msu.edu}{sween245@msu.edu}}

\newcommand{\bP}{{{\mathbb P}}}

\newcommand\bR{{\mathbb R}}

\newcommand\bS{{\mathbb S}}
\newcommand{\bT}{{\mathbb T}}

\newcommand\bZ{{\mathbb Z}}

\DeclareMathOperator{\BiRic}{BiRic}

\DeclareMathOperator{\Hess}{Hess}

\newcommand{\eps}{{\epsilon}}

\newcommand{\Ric}{\mathrm{Ric}}

\def\XXint#1#2#3{{\setbox0=\hbox{$#1{#2#3}{\int}$ }
\vcenter{\hbox{$#2#3$ }}\kern-.59\wd0}}

\title{Volumes, areas, and lengths in $\bS^1\times\bR\bP^3$}

\begin{document}


\begin{abstract}
    We characterize the product of a constant curvature $\bR\bP^3$ with a circle among Riemannian metrics on $\bS^1\times \bR\bP^3$ with positive BiRicci curvature in terms of rigid upper bounds for minimizing $\bR\bP^3$'s, $\bR\bP^2$'s, and $\bR\bP^1$'s. Additionally, area upper bounds are established for minimizing nonorientable surfaces in Riemannian $n$-manifolds, $3\leq n\leq 7$, with positive $(n-2)$-intermediate curvature admitting an odd-degree map to $\bT^{n-3}\times \bR\bP^3$. 
    The inequalities are shown using weighted minimal slicing techniques.
\end{abstract}
\maketitle

\section{Introduction}

Fundamental geometric intuition dictates that manifolds which satisfy positive curvature lower bounds are in some way collapsed or small. Even the weakest positivity condition, positive scalar curvature, implicates the positivity of some plane's sectional curvature in each tangent space, suggesting a 2-dimensional furling and hinting at the existence of small area surfaces. This line of reasoning is borne out in numerous settings, first by Schoen--Yau \cite{SchoenYauExistenceIncompressibleMinimalSurf} and Bray--Brendle--Neves \cite{BrayBrendleNevesRigidityofAreaMinSpheres} who demonstrated a sharp 2-systole upper bound for positive scalar curvature 3-manifolds, which was later generalized to higher dimensions by Zhu \cite{ZhuRigidityofAreaMinSpheres}, Chen--Hong \cite{ChenHongHomologicalksystole}, and Chu--Lee--Zhu \cite{ChuLeeZhuHomologicalnsystole}. A delicate recasting of these ideas occurs upon replacing embedded spheres with real projective planes. In \cite{BrayBrendleEichmairNevesAreaMinimizingProjectivePlanes}, Bray--Brendle--Eichmair--Neves study the area of the smallest embedded $\bR\bP^2$ in a closed Riemannian 3-manifold $(M^3,g)$. To fix notation: let $(M^n,g)$ be a Riemannian manifold and define 
\[
\mathscr{F}(M) := \{S\subset M\big{|} S \text{ embedded, homeomorphic to } \bR\bP^2, [S]\neq0\in H_2(M;\mathbb{Z}_2)\}
\]
and $\mathscr{A}(M,g):=\inf_{S\in \mathscr{F}}|S|$. They proved that if $\mathscr{F}(M)\neq\emptyset$ and the scalar curvature satisfies $R\geq 6$, then $\mathscr{A}(M,g)$ satisfies $\mathscr{A}(M,g)\leq 2\pi$ with equality if and only if $(M,g)$ is isometric to $(\bR\bP^3,g_{rd})$, where $g_{rd}$ is the round metric of constant sectional curvature equal to one. Our goal here is to study similar phenomena in higher dimensions. In particular, we prove a rigid geometric inequality for Riemannian metrics on $\bS^1\times\bR\bP^3$ that have the stronger curvature $\BiRic\geq 2$.

Shen--Ye \cite{ShenYeOnStableMinimalBiRicci,ShenYeOnGeometryandTopologyBiRicci} introduced the concept of BiRicci curvature and studied its influence on stable minimal submanifolds. For $n\in\{3,4,5\},$ Shen--Ye proved that stable minimal hypersurfaces of Riemannian $n$-manifolds with $\BiRic\geq n-2$ have a uniform diameter estimate. 
We recall the definition of BiRicci curvature and comment on its relation to scalar curvature.

\begin{definition}
   Given a Riemannian manifold $(M^n,g)$, $p\in M$, and orthonormal $e_1,e_2\in T_pM$, the BiRicci curvature at $p$ of $\{e_1,e_2\}$ is defined as 
   \[
   \BiRic(e_1,e_2):=\Ric(e_1,e_1)+\Ric(e_2,e_2)-\sec(e_1,e_2)
   \]
   and for $p\in M$, we define 
    \[
    \BiRic(p):=\inf\left\{\BiRic(e_i,e_j)\big{|}\{e_i,e_j\} \text{ are orthonormal in } T_pM\right\}.
    \]
   
\end{definition}
\begin{remark}
    Let $(M^n,g)$ be a Riemannian $n$-manifold such that $\BiRic\geq \kappa$. Then $R\geq\frac{n(n-1)}{2n-3}\kappa.$ Moreover, when $n=2,3$, $\BiRic(p)=\frac{1}{2}R(p)$.
\end{remark}

We are now ready to state our first main result, which is a generalization to four dimensions of the projective plane area estimate \cite[Theorem 1]{BrayBrendleEichmairNevesAreaMinimizingProjectivePlanes}.

\begin{mainthm}\label{t:mainrp^3}
   If $g$ is a Riemannian metric on $\bS^1\times \bR\bP^3$ with $\BiRic\geq2$, then 
    \begin{equation}\label{eq:intromainthem}
        {\mathscr{A}}(\bS^1\times\bR\bP^3,g)\leq 2\pi.
    \end{equation}
     If, additionally, equality is achieved in \eqref{eq:intromainthem}, then a cover of $(\bS^1\times \bR\bP^3,g)$ is isometric to the product $\mathbb{R}\times\bR\bP^3$ where $\bR\bP^3$ is equipped with the metric of constant curvature 1.
\end{mainthm}

In fact, the main steps in the proof of Theorem \ref{t:mainrp^3} also reveal the following sharp systolic bound. Recall that the systole $\mathrm{sys}(M,g)$ is the smallest length of a noncontractible loop in $M$.

\begin{mainthm}\label{t:systole}
       If $g$ is a Riemannian metric on $\bS^1\times \bR\bP^3$ such that $\BiRic\geq2$, then
    \begin{equation}\label{eq:intromaincor2}
         \mathrm{sys}(\bS^1\times\bR\bP^3, g)\leq \pi.
    \end{equation}
     If, additionally, equality is achieved in \eqref{eq:intromaincor2}, then a cover of $(\bS^1\times \bR\bP^3,g)$ is isometric to the product $\mathbb{R}\times\bR\bP^3$ where $\bR\bP^3$ is equipped with the metric of constant curvature 1.
\end{mainthm}
\noindent{}It's interesting to compare this to a result of Shen--Ye \cite{ShenYeOnStableMinimalBiRicci}  (cf. \cite[Theorem 3.2.5]{MaUrysohnWidth}) on the $(n-2)$-homology fill radius $r^H_{n-2}(M,g)$ of a Riemannian manifold $(M^n,g)$. 
In particular, they showed that a null-homologous surface $\Sigma$ in a 4-manifold with $\BiRic\geq 2$ must already bound within the neighborhood of distance $\pi$ about $\Sigma$.

We also prove a rigid inequality for 3-dimensional embedded projective spaces.

\begin{mainthm}\label{t:3systole}
       If $g$ is a Riemannian metric on $\bS^1\times \bR\bP^3$ such that $\BiRic\geq2$, then
    \begin{equation}\label{eq:intromaincor3}
         \inf\{|N^3|\;\big{\vert}\; N^3\subset \bS^1\times \bR\bP^3\text{ is an embedded }\bR\bP^3 \}\leq \pi^2.
    \end{equation}
     If, additionally, equality is achieved in \eqref{eq:intromaincor3}, then a cover of $(\bS^1\times \bR\bP^3,g)$ is isometric to the product $\mathbb{R}\times\bR\bP^3$ where $\bR\bP^3$ is equipped with the metric of constant curvature 1.
\end{mainthm}

Speaking generally, sharp minimal area upper bounds under positive curvature conditions are obtained by analyzing the stability inequality satisfied by minimizers. When the normal bundle of a hypersurface is trivial, the geometric consequences of stability have been well-explored. However, for hypersurfaces with nontrivial normal bundle (such as $\bR\bP^2\subset\bR\bP^3$), it is less clear how to wield the stability condition, and much less is known concerning their geometry. An early and influential work in our context is Ross \cite{RossTheSecondVariationofNonorientable}, which makes use of the Hersch Trick to construct effective variations for minimizers with nontrivial normal bundle in dimension 2. The area bounds produced with this technique are sharp only when the minimizer is a projective plane. A modification of this approach is employed in Theorems \ref{t:mainrp^3} and \ref{t:systole}, where the ambient topology combines with $\BiRic>0$ to produce minimizing projective planes.

More precisely, the main technical input to prove Theorem \ref{t:mainrp^3} is a bound on the area for an embedded $\bR\bP^2$ in a Riemannian 3-manifold $(M^3,g)$ which admits a positive $w$ satisfying $-\alpha\Delta w +\frac12 Rw\geq\Lambda w$ for some fixed $\alpha\in[0,2]$ and $\Lambda>0$. For $\alpha=1$ this condition arises in the context of stable minimal hypersurfaces in manifolds with scalar curvature at least $\Lambda$, where $w$ is the principal eigenfunction of the stability operator. The following is an extension of the work of Bray, Brendle, Eichmair, and Neves \cite{BrayBrendleEichmairNevesAreaMinimizingProjectivePlanes} and should be compared with Schoen--Yau \cite[Proposition 1]{SchoenYauTheExistanceofaBlackhole} and Gromov--Lawson \cite[Theorem $\mathrm{G}_2$]{GromovLawsonPositiveScalarDirac}.

\begin{prop}
    Fix $\alpha\in[0,2]$ and let $(M^3,g)$ be a closed connected Riemannian manifold. Assume there exists a positive function $w\in C^\infty(M)$ such that $-\alpha\Delta w+\frac{1}{2} R w \geq \Lambda w>0$ and that $\mathscr{F}(M) \neq \emptyset$.
    Then  
    \begin{equation}\label{eq:spectralRP3intro}
         \mathscr{A}(M,g)\leq \frac{6\pi}{\Lambda}.
    \end{equation}
    If, additionally, equality is achieved in \eqref{eq:spectralRP3intro} then $(M,g)$ is isometric to $(\bR\bP^3, \frac{3}{\Lambda_\alpha} g_{rd})$, where $\Lambda_\alpha$ is the first eigenvalue of $-\alpha\Delta +\frac{1}{2} R.$
\end{prop}
\begin{remark}
    Inequality \eqref{eq:spectralRP3intro} holds for the full range $\alpha\in[0,4]$, see Proposition \ref{prop: RP2Sys}. However, it is unknown if this inequality is rigid for $\alpha>2$.
\end{remark}

Using similar techniques, we also investigate the area for an embedded nonorientable surface in a Riemannian $n$-manifold $(M^n,g)$ with positive $(n-2)$-intermediate curvature. As noted above, when the surface is not a projective plane, our methods are not sharp. In \cite{BrendleHirschJohneAGeneralGeroch}, Brendle--Hirsch--Johne introduced a type of $k$-intermediate curvature and studied the interaction between its positivity and certain weighted minimal slicings. The later work of Chen--Hong \cite{ChenHongHomologicalksystole} established sharp systolic inequalities for manifolds with positive intermediate curvature. 

\begin{definition}
    Let $(M^n,g)$ be an $n$-dimensional Riemannian manifold and $1\leq k\leq n$. Let $\{e_1,\ldots,e_k\}$ be a collection of orthonormal vectors at $p\in M$  and extend them to an orthonormal basis $\{e_1,\ldots,e_n\}$ of $T_pM$. Set
    \[
    \mathcal{C}_k^M(e_1,\ldots,e_k): = \sum_{i=1}^k \sum_{j=i+1}^n \mathrm{Rm}(e_i,e_j,e_i,e_j),
    \]
    and define the $k$-intermediate curvature at $p$ by
    \[
    \mathcal{C}_k^M(p):=\inf\left\{\mathcal{C}_k^M(e_1,\ldots,e_k)\big{|}\{e_1,\ldots e_k\} \text{ are orthonormal in } T_pM\right\}.
    \]
\end{definition} 
\begin{remark}
    Notice that $\mathcal{C}_1^M(e_1)=\Ric(e_1,e_1)$ and that $\mathcal{C}_2^M$ agrees with the BiRicci curvature.
\end{remark}
Before we state our last result, we fix some notation. Given a Riemannian manifold $(M,g)$ that contains a $\mathbb{Z}_2$-homologically nontrivial nonorientable embedded surface, define 
\[
\widetilde{\mathscr{F}}(M) :=  \{S^2\subset M\;\vert\; S \text{ is embedded, } [S]\neq0\in H_2(M;\mathbb{Z}_2)\}
\]
and $\widetilde{\mathscr{A}}(M,g):=\inf_{S\in \widetilde{\mathscr{F}}}|S|$.With these definitions in hand, we state the final main result.

\begin{mainthm}\label{t:nonormain}
Assume $3\leq n\leq 7$. Let $N^3$ be a closed oriented manifold such that $H^1(N;\bZ_2)\neq 0$. Let $(M^n,g)$ be a closed, connected, oriented Riemannian $n$-manifold such that $\mathcal{C}^{(M,g)}_{n-2}\geq\Lambda$ which admits an odd degree map $f:M\to \bT^{n-3}\times N^3$. Then   
\[
    \widetilde{\mathscr{A}}(M,g)\leq \frac{4\pi}{\Lambda}.
    \]
\end{mainthm}
\noindent{}Theorem \ref{t:nonormain} is related to a result of Marques--Neves \cite[Theorem 4.7]{MarquesNevesRigidityofMinMaxMinimalSpheres} for $3$-manifolds, which assumes a $R\geq6$ and pointwise positivity of Ricci curvature and uses the Ricci flow. It's worth remarking that the inequality of Theorem \ref{t:nonormain} is not sharp. To see this, consider the round lens space $L(4,1)$. This manifold has Ricci curvature equal to $\Lambda=2$ and the minimal nonorientable surface area is realized by the Klein bottle quotient of the Clifford torus, which has area $\frac{2\pi^2}{4}<\frac{4\pi}{2}$.

As mentioned above, the $\BiRic$ lower bound imposed in Theorem \ref{t:mainrp^3} is used in a technical topological lemma to ensure the existence of a minimizing $\bR\bP^2$. However, from a purely geometric perspective, the weaker scalar curvature bound $R\geq6$ is expected to be sufficient. In particular, the following conjecture seems plausible and remains open.
\begin{con}\label{conj:first}
    If a Riemannian metric $g$ on $\bS^1\times\bR\bP^3$ has $R\geq 6$, then $\mathscr{A}(\bS^1\times\bR\bP^3,g)\leq 2\pi$. If, additionally, equality holds, then the universal cover splits as the product of flat $\bR$ and the unit sphere.
\end{con}
In analogy with the $2$-systole of positive scalar curvature metrics on $\bS^1\times \bS^2$ results in \cite{ZhuRigidityofAreaMinSpheres}, one may expect a generalization of Conjecture \ref{conj:first} to manifolds which merely admit an odd-degree map onto $\bS^1\times\bR\bP^3$. However, there exist degree 1 maps $L(6,1)\to\bR\bP^3$, see \cite{ShastriZvengrowskiTypeof3manifold}, and $L(6,1)$ contains no embedded projective planes, a fact which can be deduced from  \cite[Theorem 10.12]{BredonTopologyGeometry}. One might think to replace $\mathscr{A}$ with $\widetilde{\mathscr{A}}$ in a more general context, but the minimal area of a nonorientable surface in the round $L(6,1)$ appears to be unknown\footnote{We conjecture the minimal area of a nonorientable surface in a round $L(6,1)$ is realized by the quotient of the genus $4$  Lawson surface $\xi_{2,2}$.} and it is unclear what sort of sharp nonorientable area bounds might hold in this setting.


\subsection{Outline} The main technique in all proofs is a weighted minimal hypersurface slicing argument. To prove, Theorem \ref{t:mainrp^3}, Theorem \ref{t:systole}, and Theorem \ref{t:3systole}, we find a minimizer in $[\{*\}\times\bR\bP^3]$ to produce a hypersurface $\Sigma$. Due to the uniform positive BiRicci curvature, we conclude that the induced metric on $\Sigma$ has positive spectral Ricci curvature, which implies $\Sigma$ is a three-dimensional spherical space form by Perelman's resolution of the Poincar\'{e} conjecture \cite{PerelmanRicciFlowwithSurgery, PerelmanFiniteExtinction, PerelmanEntropyformula} and the Bonnet--Myers type result of Antonelli--Xu \cite{AntonelliXuNewSpectralBishopGromov}. Combining this with Lemma \ref{lem: topologicallemma}, which is the content of Appendix \ref{s:appendix}, we show that $\Sigma$ is diffeomorphic to $\bR\bP^3$. Thus, there is an embedded $\bR\bP^3$ whose induced metric on $\Sigma$ has positive spectral Ricci and so positive spectral scalar curvature. These curvature conditions are then used to prove the rigid inequalities in Theorem \ref{t:mainrp^3}, Theorem \ref{t:systole}, and Theorem \ref{t:3systole}.

The paper is structured as follows: In Section \ref{s:weightedareafirstandsecond}, we recall the first and second variations of a minimizer of a weighted area functional. In Section \ref{s:inequalityRp2systole} and Section \ref{s:rigidityRP2systole}, we prove a generalization of the sharp $\bR\bP^2$-systolic inequality of Bray--Brendle--Eichmair--Neves \cite{BrayBrendleEichmairNevesAreaMinimizingProjectivePlanes} for $3$-manifolds satisfying positive spectral curvature lower bounds. In particular, in Section \ref{s:inequalityRp2systole}, we show the inequality by utilizing the first and second variations of a minimizer of a weighted area functional and the Hersch trick. In Section \ref{s:rigidityRP2systole}, we establish the rigidity of this $3$-dimensional $\bR\bP^2$-systolic inequality by analyzing the first eigenvalue of $-\alpha\Delta+\frac{1}{2}R$ along Ricci flow and applying a result of Cao \cite{CaoFirstEigenvaluesofGeometricOperators}. Section \ref{s:geometricinequalitiesS1xRp3} contains the proofs of  Theorem \ref{t:mainrp^3}, Theorem \ref{t:systole}, and Theorem \ref{t:3systole}. To prove the inequality in Theorem \ref{t:mainrp^3}, one produces an area-minimizing $\bR\bP^3$ which satisfies the spectral scalar curvature bound needed to apply Section \ref{s:inequalityRp2systole}. To prove the inequality in Theorem \ref{t:systole}, we argue similarly to the proof of Theorem \ref{t:mainrp^3} and use Pu's systolic inequality \cite{PuInequality}. The inequality of Theorem \ref{t:3systole} replies on a similar argument supplemented by the Bishop--Gromov type result of Antonelli--Xu \cite{AntonelliXuNewSpectralBishopGromov}. The rigidity statements broadly follow the argument of Bray--Brendle--Neves in \cite[\S 3]{BrayBrendleNevesRigidityofAreaMinSpheres}. To wit, we show that the area-minimizing $\bR\bP^3$ is isometric to the round $\bR\bP^3$ with $\sec\equiv 1$. We then use the implicit function theorem to produce a constant mean curvature foliation, which can be shown to have constant mean curvature zero on each leaf. This foliation is then used to construct the desired cover.

For Theorem \ref{t:nonormain}, we use similar techniques to those already outlined, but utilizing a weighted minimal hypersurface slicing result for $k$-intermediate curvature, reviewed in Section \ref{s:weightedslicingIntermediatecurvature}. The bottom slice will be a $3$-dimensional manifold whose induced metric has positive spectral Ricci curvature. In Section \ref{s:weightedslicingIntermediatecurvature}, we prove an upper bound for the minimum area of embedded nonorientable surfaces in Riemannian 3-manifolds whose metrics satisfy this spectral condition, proving Theorem \ref{t:nonormain}. 

\subsection{AI declaration} 
Prior to our final draft, our only instance of AI use was to prompt Gemini 3.5 Flash-Light for a proof of the topological Lemma \ref{lem: topologicallemma}, which ultimately led us to the argument presented in the appendix. After finishing the paper, we prompted GPT-6 to act as a referee. The report it produced pointed out several minor issues. While these were legitimate technical errors, they would have caused little confusion to experts in the field if left unchanged. The most significant of these issues was with an earlier version of Theorem \ref{t:nonormain}, which previously claimed to estimate the areas of surfaces of a certain genus determined by $M$. The present statement of Theorem \ref{t:nonormain} is what we had actually already proven.

\section{Weighted Area First and Second Variations}\label{s:weightedareafirstandsecond}
In this section, we will recall the first and second variations of a weighted area functional. To that end, let $(M^n,g)$ be a Riemannian $n$-manifold and let $u \in C^\infty(M)$ be a positive function. Consider the weighted area functional on hypersurfaces $S^{n-1}\subset M$:
\[
E_u(S)=\int_S u \, dA.
\]
Next we state the first variation of $E_u$.

\begin{prop}[First Variation]\label{FirstVariation}
    Let $S^{n-1}\subset M^n$ be a closed two-sided hypersurface (i.e. $S$ admits a unit normal $\nu$). Let $S_t$ be a smooth 1-parameter family of hypersurfaces with $S_0=S$ with normal speed $\varphi$ at $t=0$. Then
    \[
   \left. \frac{d}{dt}\right|_{t=0}E_u(S_t)= \int_S \left(Hu+\langle\nabla u , \nu\rangle\right)\varphi\, dA,
    \]
    where $H$ is the trace of the second fundamental form $A(X,Y) = \langle\nabla_X\nu,Y\rangle$ of $S$.
    Furthermore, critical points of $E_u$ satisfy
    \[
    H=-\frac{\langle\nabla u ,\nu\rangle}{u}.
    \]
\end{prop}

Now we consider the second variation of $E_u$ at a critical point. The following consequence of the second variation of $E_u$ is the primary geometric tool used to prove our main results.
\begin{prop}[Stability Inequality]\label{prop: Stability Inequality}
    Let $\Sigma^{n-1}\subset M^n$ be a closed two-sided hypersurface with unit normal $\nu$, which is a local minimizer of $E_u$. 
    Then for all $\psi\in C^{\infty}(\Sigma)$,
\begin{equation}\label{eq: FullStabilityInequalityIBP}
    \begin{aligned}
         \int_\Sigma  &\left[\left(\frac12R-\frac{\Delta u}{u}\right)\psi^2 + \frac{n}{2(n-1)} \psi^2 \frac{\langle\nabla u,\nu\rangle^2}{u^2} \right]\, dA\\
        &\leq   \int_\Sigma \left[|\nabla_\Sigma \psi|^2 + \psi \langle\nabla_\Sigma \psi ,\nabla_\Sigma \log u\rangle -\frac34 \psi^2 |\nabla_\Sigma \log u|^2 +\frac12 \psi^2R_\Sigma\right]\, dA.
    \end{aligned}
\end{equation}
\end{prop}

\begin{proof}
    We first compute the second variation of $E_u$ at a local minimizer $\Sigma$.
    \begin{align*}
        0&\leq   \left.\frac{d^2}{dt^2}\right|_{t=0}E_u(\Sigma_t)\\
        &=\int_\Sigma -u \varphi\Delta_\Sigma \varphi-\varphi\langle\nabla_\Sigma u, \nabla_\Sigma \varphi\rangle + \varphi^2\nabla^2_{\nu\nu}u - u \varphi^2\left( |A|^2+\mathrm{Ric}(\nu,\nu)+H^2\right) \, dA.
    \end{align*}

Next we rearrange the inequality, use $\nabla^2_{\nu\nu}\phi=\Delta \phi-\Delta_\Sigma \phi - H\nu \phi$, and apply the Schoen--Yau rearrangement by using $\mathrm{Ric}(\nu,\nu) = \frac12\left(R-R_\Sigma-|A|^2 + H^2\right)$ to get 
\begin{align*}
      \int_\Sigma  \varphi^2(\Delta_\Sigma u-&\Delta u + H\langle\nabla u,\nu\rangle) + u\varphi^2\left( \frac12 R -\frac12 R_\Sigma + \frac12|A|^2 + \frac32 H^2\right) \, dA \\
      &\leq   \int_\Sigma  -u \varphi\Delta_\Sigma \varphi-\varphi\langle\nabla_\Sigma u, \nabla_\Sigma \varphi\rangle\,dA.
\end{align*}
Now, use the trace-norm inequality on $|A|^2$, recall $H=-\frac{\langle\nabla u, \nu\rangle}{u}$, and use $\varphi=u^{-\frac12}\psi$.

\begin{equation}\label{eq: usechoiceofvariation}
\begin{aligned}
    \int_\Sigma  \left(\frac12R-\frac{\Delta u }{u}\right)\psi^2 &+ \frac{n}{2(n-1)} \psi^2 H^2 \, dA\\
    \leq   \int_\Sigma -u^{\frac12}\psi\Delta_\Sigma& (u^{-\frac12}\psi)-u^{-\frac12}\psi\langle\nabla_\Sigma u, \nabla_\Sigma(u^{-\frac12}\psi)\rangle- \psi^2\frac{\Delta_\Sigma u}{u} +\frac12\psi^2 R_\Sigma \,dA.
\end{aligned}
\end{equation}
Now we note that 
\begin{align*}
    u^{\frac12}\psi\Delta_\Sigma (u^{-\frac12}\psi) &= u^{\frac12} \psi\left(u^{-\frac12} \Delta_\Sigma \psi + 2\langle\nabla_\Sigma u^{-\frac12},\nabla_\Sigma \psi\rangle + \psi\Delta_\Sigma u^{-\frac12}\right)\\
    &=u^{\frac12}\psi \left(u^{-\frac12} \Delta_\Sigma \psi - u^{-\frac32}\langle\nabla_\Sigma  u,\nabla_\Sigma \psi\rangle + \psi\left(-\frac12 u^{-\frac32} \Delta_\Sigma u + \frac34 u^{-\frac52} |\nabla_\Sigma u|^2\right)\right)\\
    &=  \psi\Delta_\Sigma \psi -\psi u^{-1}\langle\nabla_\Sigma  u,\nabla_\Sigma \psi\rangle -\frac12 \psi^2 u^{-1} \Delta_\Sigma u + \frac34 \psi^2 u^{-2} |\nabla_\Sigma u|^2
\end{align*}
and that
\begin{align*}
    u^{-\frac12}\psi\langle\nabla_\Sigma u, \nabla_\Sigma(u^{-\frac12}\psi)\rangle &= u^{-\frac12}\psi\left(u^{-\frac12}\langle \nabla_\Sigma u,\nabla_\Sigma \psi\rangle-\frac12 u^{-\frac32}\psi|\nabla_\Sigma u|^2\right)\\
    &=\psi u^{-1}\langle \nabla_\Sigma u,\nabla_\Sigma \psi\rangle - \frac12 \psi^{2}u^{-2}|\nabla_\Sigma u|^2
\end{align*}
Therefore,
\[
-u^{\frac12}\psi\Delta_\Sigma (u^{-\frac12}\psi)-u^{-\frac12}\psi\langle\nabla_\Sigma u, \nabla_\Sigma(u^{-\frac12}\psi)\rangle = -\psi\Delta_\Sigma \psi + \frac12\psi^2\frac{\Delta_\Sigma u }{u } - \frac14 \psi^2\frac{|\nabla_\Sigma u|^2}{u^2}
\]

Now, we use these identities in \eqref{eq: usechoiceofvariation}
\begin{equation}
    \begin{aligned}
        \int_\Sigma  &\left(\frac12R-\frac{\Delta u}{u}\right)\psi^2 + \frac{n}{2(n-1)} \psi^2 H^2 \, dA\\
        &\leq   \int_\Sigma -\psi\Delta_\Sigma \psi -\frac12\psi^2\frac{\Delta_\Sigma u }{u } - \frac14 \psi^2\frac{|\nabla_\Sigma u|^2}{u^2} +\frac12\psi^2 R_\Sigma \,dA.\\
        &= \int_\Sigma -\psi\Delta_\Sigma \psi -\frac12 \psi^2\Delta_\Sigma\log u - \frac34\psi^2\frac{|\nabla_\Sigma u|^2}{u^2} +\frac12\psi^2 R_\Sigma \,dA.
    \end{aligned} 
\end{equation}
Finally, we integrate by parts to conclude the proof.
\begin{equation}
    \begin{aligned}
         \int_\Sigma  &\left(\frac12R-\frac{\Delta u}{u}\right)\psi^2 + \frac{n}{2(n-1)} \psi^2 H^2 \, dA\\
        &\leq   \int_\Sigma |\nabla_\Sigma \psi|^2 + \psi \langle\nabla_\Sigma \psi ,\nabla_\Sigma \log u\rangle -\frac34 \psi^2 |\nabla_\Sigma \log u|^2 +\frac12 \psi^2R_\Sigma\, dA.
    \end{aligned}
\end{equation}
\end{proof}

The next statement specializes the above stability inequality to the case when the ambient manifold $M$ satisfies a lower spectral curvature bound.
\begin{cor}\label{cor: dim3alphastabilityinequality}
   Assume $\alpha\in\left[0,4\right]$. Let $(M^3,g)$ be a Riemannian manifold such that there exists a positive $w\in C^\infty(M)$ such that $-\alpha\Delta w +\frac{1}{2}R w\geq \Lambda w>0.$ Let $\Sigma^2\subset M^3$ be a compact two-sided surface that minimizes $E_{w^\alpha}$. 
   Then for all $\psi\in C^\infty(\Sigma)$, the following holds
   \begin{equation}
        \begin{aligned}
        \Lambda \int_\Sigma  \psi^2 dA  \leq \int_\Sigma |\nabla_\Sigma \psi|^2 + \frac12\langle\nabla_\Sigma \psi^{2} ,\nabla_\Sigma\log w^\alpha\rangle +\frac12 R_\Sigma\psi^2\, dA.
    \end{aligned}
    \end{equation}
\end{cor}
\begin{proof}
     Consider the weighted area functional $E_{w^\alpha}(S)=\int_S w^\alpha \, dA$. By taking $u=w^\alpha$ in Proposition \ref{prop: Stability Inequality}, \eqref{eq: FullStabilityInequalityIBP} implies
      \begin{align*}
         \int_\Sigma  &\left(\frac12R-\alpha\frac{\Delta w}{w}\right)\psi^2  + \left(\frac{3\alpha^2}{4} -\alpha(\alpha-1)\right) \frac{\langle\nabla w,\nu\rangle^2}{w^2}\psi^2 \, dA\\
        &\leq   \int_\Sigma |\nabla_\Sigma \psi|^2 + \alpha w^{-1}\psi \langle\nabla_\Sigma \psi ,\nabla_\Sigma w\rangle +\left(\alpha(\alpha-1)-\frac34 \alpha^2\right)\frac{|\nabla_\Sigma  w|^2}{w^2}\psi^2 +\frac12 R_\Sigma\psi^2\, dA.
    \end{align*}
    Therefore, by the assumption on $\alpha$ and $w$ we have
    \begin{equation}
        \begin{aligned}
        \Lambda \int_\Sigma  \psi^2 dA  \leq \int_\Sigma |\nabla_\Sigma \psi|^2 + \frac12\langle\nabla_\Sigma \psi^{2} ,\nabla_\Sigma\log w^\alpha\rangle +\frac12 R_\Sigma\psi^2\, dA.
    \end{aligned}
    \end{equation}
\end{proof}

\section{An inequality for the $\bR\bP^2$-systole under positive spectral scalar curvature}\label{s:inequalityRp2systole}
In this section, we show a bound on the area for an embedded $\bR\bP^2$ in a Riemannian 3-manifold $(M^3,g)$ such that for some fixed $\alpha\in[0,4]$ and $\Lambda_\alpha>0$ there is a positive function $w\in C^\infty(M)$ such that $-\alpha\Delta w +\frac12 Rw\geq\Lambda_\alpha w$. This is an extension of the work of Bray, Brendle, Eichmair, and Neves \cite{BrayBrendleEichmairNevesAreaMinimizingProjectivePlanes}. 

 Recall the following lower bound of $\mathscr{A}$ from \cite{BrayBrendleEichmairNevesAreaMinimizingProjectivePlanes}, which is an application of Pu's inequality \cite{PuInequality}.

\begin{lemma}[\normalfont{\cite[Corollary 2.2]{BrayBrendleEichmairNevesAreaMinimizingProjectivePlanes}}]\label{lem: pi1systolicinequality}
    Let $M^3$ be a closed oriented $3$-manifold. If $\mathscr{F}(M)\neq\emptyset$, then $\mathscr{A}(M,g)\geq \frac{2}{\pi} \mathrm{sys}(M, g)^2 >0$, where $\mathrm{sys}(M,g)$ denotes the infimum of lengths of homotopically nontrivial loops in $M$.
\end{lemma}

We are now ready to prove the main result of this section, which is the primary tool used to obtain the area upper bound of Theorem \ref{t:mainrp^3}.

\begin{prop}\label{prop: RP2Sys}
    Assume $\alpha\in[0,4]$. Let $(M^3,g)$ be a closed connected Riemannian manifold. Assume there exists a positive function $w\in C^\infty(M)$ such that $-\alpha\Delta w+\frac{1}{2} R w \geq \Lambda w>0.$ Assume $\mathscr{F}(M) \neq \emptyset$.
    Then  
    \[
    \mathscr{A}(M,g)\leq \frac{6\pi}{\Lambda}.
    \]
\end{prop}

\begin{proof}

   Consider $E_{w^\alpha}(S)=\int_S w^\alpha \,dA$. We note that, by Lemma \ref{lem: pi1systolicinequality},
   \[
   \inf_{S\in\mathscr{F}} E_{w^\alpha}(S) \geq \mathscr{A}(M,g)\inf_M w^\alpha\geq \frac2\pi\mathrm{sys}(M,g)^2\inf_M w^\alpha >0.
   \]
   Using the work of Meeks, Simon, Yau \cite{MeeksSimonYauEmbeddedMinimalSurfaces} (cf. \cite[Proposition 2.3]{BrayBrendleEichmairNevesAreaMinimizingProjectivePlanes}), there exists $\Sigma\in\mathscr{F}$ such that
    \[
        \int_\Sigma w^\alpha\,dA=\inf_{S\in\mathscr{F}}E_{w^\alpha}(S).
    \]
Formally speaking, the work \cite{MeeksSimonYauEmbeddedMinimalSurfaces} deals with the unweighted area functional, though we may obtain our $\Sigma$ by applying their result to a conformally related metric.
If $\Sigma$ is 2-sided, then we may directly apply Corollary \ref{cor: dim3alphastabilityinequality} with $\psi=1$, which implies that
\[
\Lambda_\alpha |\Sigma| \leq \int_\Sigma \frac12 R_\Sigma\, dA =2\pi \chi(\Sigma)\leq 2\pi,
\]
as claimed.

Now assume that $\Sigma$ is one-sided, then consider its universal cover $(\tilde{\Sigma},\tilde{g})$ with deck transformation $\tau$, where $\tilde{g}$ is the pullback metric. Note that any $\tilde{\psi}\in C^{\infty}(\widetilde\Sigma)$ satisfying $\tilde{\psi}(\tau(x))=-\tilde{\psi}(x)$ descends to a section of the normal bundle of $\Sigma$, and hence

\begin{align}\label{eq:mainproof-stability1}
    \Lambda_\alpha \int_{\tilde{\Sigma}}  \tilde{\psi}^2 \, dA_{\tilde{g}}
    &\leq \int_{\tilde{\Sigma}} 
    |\nabla_{\tilde{\Sigma}} \tilde{\psi}|^2
    + \frac12 \left\langle \nabla_{\tilde{\Sigma}} \tilde{\psi}^{2} ,
    \nabla_{\tilde{\Sigma}}\log w^\alpha \right\rangle
    + \frac12 R_{\tilde{\Sigma}}\tilde{\psi}^2
    \, dA_{\tilde{g}}.
\end{align}
Denote by $\mathbb{R}\bP^2$ the standard model for the real projective plane obtained by taking the quotient of the unit sphere $\mathbb{S}^2$ by the antipodal map. By uniformization, there is a diffeomorphism $\Phi:\mathbb{R}\bP^2\to\Sigma$ so that $\Phi^* g$ is conformal to the round metric of curvature 1.
By lifting this data, we obtain a diffeomorphism $\widetilde\Phi:\mathbb{S}^2\to \widetilde\Sigma$ and a smooth function $f$ on $\mathbb{S}^2$ such that $\widetilde\Phi^*\tilde{g}=e^{2f}g_{rd}$ where $g_{rd}$ is the unit sphere metric, which moreover satisfy $\tau\Phi(x)=\Phi(-x)$ and $f(-x)=f(x)$. 
Translating \eqref{eq:mainproof-stability1} to this setting, for all $\tilde\psi\in C^\infty(\mathbb{S}^2)$ satisfying $-\tilde\psi(x)=\tilde\psi(-x)$, we have
\begin{align*}
    \Lambda_\alpha \int_{\bS^2}  \tilde{\psi}^2 e^{2f}dA_{g_{rd}}  \leq \int_{\bS^2} |\nabla_{g_{rd}} \tilde{\psi}|^2 + \frac12\langle\nabla_{g_{rd}} \tilde{\psi}^{2} ,\nabla_{g_{rd}}\log w^\alpha\rangle +\frac12 \left(R_{g_{rd}}-2\Delta_{g_{rd}}f\right)\tilde{\psi}^2\, dA_{{g_{rd}}}.
\end{align*}

If $x_j$, $j=1,2,3$, denote the coordinate functions on $\mathbb{R}^3$, note that their restriction $\phi_j$ to $\mathbb{S}^2$ satisfy $\phi_j(-x)=-\phi_j(x)$ for each $j=1,2,3$. Thus, we may apply the above stability inequality to obtain
\begin{align}\label{eq:mainproof-stab2}
\begin{split}
   &\sum_{j=1}^3 \Lambda_\alpha \int_{\bS^2}  \phi_j^2 e^{2f}dA_{g_rd}  \\
   &\leq \sum_{j=1}^3\int_{\bS^2} |\nabla_{g_{rd}} \phi_j|^2 + \frac12\langle\nabla_{g_{rd}} \phi^2_j ,\nabla_{g_{rd}}\log w^\alpha\rangle +\frac12 \left(R_{g_{rd}}-2\Delta_{g_{rd}}f\right)\phi_j^2\, dA_{{g_{rd}}}.
\end{split}
\end{align}
To further compute the above quantities, recall that $\Delta_{g_{rd}}\phi_j+2\phi_j=0$, and so
\[
\sum_{j=1}^3\int_{\bS^2} |\nabla_{g_{rd}} \phi_j|^2\,dA_{g_{rd}} = \sum_{j=1}^3\int_{\bS^2}  2\phi_j^2\,dA_{g_{rd}} = 8\pi.
\]
Now, $\phi_1^2+\phi_2^2+\phi_3^2=1$ implies
\[
\sum_{j=1}^3\int_{\bS^2} \frac12\langle\nabla_{g_{rd}} \phi^2_j ,\nabla_{g_{rd}}\log w^\alpha\rangle\,dA_{g_{rd}} = \int_{\bS^2}\frac12\left\langle\nabla_{g_{rd}} \sum_{j=1}^3 \phi^2_j ,\nabla_{g_{rd}}\log w^\alpha\right\rangle\,dA_{g_{rd}} =0.
\]
Combining these observations with inequality \eqref{eq:mainproof-stab2}, we have
\begin{align*}
   \Lambda_\alpha|\tilde{\Sigma}|_{\tilde{g}}= \Lambda_\alpha \int_{\bS^2} e^{2f}dA_{g_rd}  \leq 8\pi + \int_{\bS^2} \frac12 \left(R_{g_{rd}}-2\Delta_{g_{rd}}f\right)\, dA_{{g_{rd}}} \leq 12\pi.
\end{align*}
Finally, we conclude $\Lambda_\alpha|\Sigma|_g=\frac{1}{2}\Lambda_\alpha|\tilde{\Sigma}|_{\tilde{g}}\leq 6\pi.$
\end{proof}

\section{Rigidity for the $\bR\bP^2$-systole under positive spectral scalar curvature}\label{s:rigidityRP2systole}

This section is devoted to a rigidity statement corresponding to the area bound in Proposition \ref{prop: RP2Sys}, eventually leading to the rigidity statement of Theorem \ref{t:mainrp^3}. We adapt the Ricci flow argument employed by Bray-Brendle-Eichmair-Neves \cite{BrayBrendleEichmairNevesAreaMinimizingProjectivePlanes}. 
Our starting point is \cite[Theorem 1.5]{CaoFirstEigenvaluesofGeometricOperators}, where Cao proved the following result about the evolution of the first eigenvalue of the operator $-\alpha\Delta+\frac12R$ under Ricci flow.

\begin{theorem}\label{t: CaoResultintermsofotherPDE}
    Fix $\alpha\in(0,2]$ and suppose $(M^n, g(t)),$ $t\in[0,T)$, is a Ricci flow where $M$ is a closed connected Riemannian manifold. Denote the principal eigenvalue of  $-\alpha\Delta_{g(t)}+\frac12R_{g(t)}$ by $\Lambda_\alpha(t)$ and let $\varphi=\varphi(x,t)$ be the positive principal eigenfunction satisfying $\int_M\varphi(x,t)^2\, dV_{g(t)} =1$. Then 
    \[
    \frac{d}{dt}{\Lambda}_\alpha(t) = \frac{\alpha}{2}\int_M\left|\Ric_{g(t)}  -2\frac{\Hess_{g(t)}\varphi}{\varphi} + 2\frac{d\varphi\otimes d\varphi}{\varphi^2}\right|_{g(t)}^2\varphi^2\,dV_{g(t)} + \frac{2-\alpha}{2}\int_M |\Ric_{g(t)}|_{g(t)}^2\varphi^2\, dV_{g(t)} \geq 0.
    \]
\end{theorem}
\begin{proof}
    Note that if $\varphi=\varphi(x,t)>0$ satisfies $-\alpha\Delta_{g(t)}\varphi(x,t) + \frac{1}{2}R_{g(t)}\varphi(x,t)={{\Lambda}_\alpha}(t)\varphi(x,t)$ then $\varphi$ also satisfies
    \[
    -\Delta_{g(t)}\varphi(x,t) + \frac{1}{2\alpha}R_{g(t)}\varphi(x,t)=\frac{{\Lambda}_\alpha(t)}{\alpha}\varphi(x,t).
    \]
    Now the calculation \cite[Theorem 1.5]{CaoFirstEigenvaluesofGeometricOperators} implies
    \[
    \frac{d}{dt} \frac{\Lambda_\alpha(t)}{\alpha} = \frac{1}{2}\int_M\left|\Ric_{g(t)}  -2\frac{\Hess_{g(t)}\varphi}{\varphi} + 2\frac{d\varphi\otimes d\varphi}{\varphi^2}\right|_{g(t)}^2\varphi^2\,dV_{g(t)} + \frac{\frac{2}{\alpha}-1}{2}\int_M |\Ric_{g(t)}|_{g(t)}^2\varphi^2\, dV_{g(t)} \geq 0.
    \]
    Now, we rearrange the above expression to conclude
    \[
     \frac{d}{dt}{\Lambda}_\alpha(t) = \frac{\alpha}{2}\int_M\left|\Ric_{g(t)}  -2\frac{\Hess_{g(t)}\varphi}{\varphi} + 2\frac{d\varphi\otimes d\varphi}{\varphi^2}\right|_{g(t)}^2\varphi^2\,dV_{g(t)} + \frac{2-\alpha}{2}\int_M |\Ric_{g(t)}|_{g(t)}^2\varphi^2\, dV_{g(t)} \geq 0.
    \]
\end{proof}

Leveraging this variational formula, we derive the following differential inequality for the principal eigenvalues of a Ricci flow.

\begin{cor}\label{cor: Eigenvalue ODE}
Fix $\alpha\in(0,2]$ and suppose $(M^n, g(t)),$ $t\in[0,T)$, is a Ricci flow where $M$ is a closed connected Riemannian manifold. Denote the principal eigenvalue of  $-\alpha\Delta_{g(t)}+\frac12R_{g(t)}$ by $\Lambda_\alpha(t)$. Then 
     \begin{equation}
         \frac{d}{dt}{\Lambda}_\alpha(t)\geq \frac{4}{n}{\Lambda}_\alpha^2(t).
     \end{equation}
\end{cor}
\begin{proof}
     Let $\varphi=\varphi(x,t)$ be the positive principal eigenfunction satisfying $\int_M\varphi(x,t)^2\, dV_{g(t)} =1$. By applying Theorem \ref{t: CaoResultintermsofotherPDE} in the second line, the trace-norm inequality in the third line, the Cauchy--Schwarz Inequality in the fourth line (recalling that $\varphi^2 dV_{g(t)}$ is a probability measure), integrating by parts in the fifth line, and using the assumption $\alpha\in(0,2]$ in the third-to-last line, we have that
    \begin{align}
    \frac{d}{dt}&{\Lambda}_\alpha(t)\notag\\
    &=\frac{\alpha}{2}\int_M\left|\Ric_{g(t)}  -2\frac{\Hess_{g(t)}\varphi}{\varphi} + 2\frac{d\varphi\otimes d\varphi}{\varphi^2}\right|_{g(t)}^2\varphi^2\,dV_{g(t)} + \frac{2-\alpha}{2}\int_M |\Ric|_{g(t)}^2\varphi^2\, dV_{g(t)}\label{eq: Forrigidty=1/4 (1)}\\
       & \geq\frac{\alpha}{2n} \int_M \left(R_{g(t)} - 2\frac{\Delta_{g(t)}\varphi}{\varphi}+2\frac{|\nabla\varphi|_{g(t)}^2}{\varphi^2}\right)^2\varphi^2\, dV_{g(t)} + \frac{2-\alpha}{2n}\int_M R_{g(t)}^2\varphi^2\, dV_{g(t)}\label{eq: Forrigidty=1/4 (2)}\\
       &\geq \frac{\alpha}{2n} \left(\int_M \left(R_{g(t)} - 2\frac{\Delta_{g(t)}\varphi}{\varphi}+2\frac{|\nabla\varphi|_{g(t)}^2}{\varphi^2}\right)\varphi^2\, dV_{g(t)}\right)^2 + \frac{2-\alpha}{2n}\left(\int_M R_{g(t)}\varphi^2\, dV_{g(t)}\right)^2\label{eq: Forrigidty=1/4 (3)}\\
       &=\frac{1}{2n}\left(\alpha\left(\int_M R_{g(t)}\varphi^2 +4|\nabla\varphi|_{g(t)}^2\, dV_{g(t)}\right)^2 + (2-\alpha)\left(\int_M R_{g(t)}\varphi^2\, dV_{g(t)}\right)^2\right)\\
      & =\frac{1}{2n}\Bigg(2\left(\int_M R_{g(t)}\varphi^2\, dV_{g(t)}\right)^2+ 8\alpha\left(\int_M R_{g(t)}\varphi^2 \, dV_{g(t)}\right)\left(\int_M |\nabla\varphi|_{g(t)}^2\, dV_{g(t)}\right) \\
      &\qquad\qquad+16\alpha\left(\int_M|\nabla\varphi|^2\, dV_{g(t)}\right)^2 \Bigg)\notag\\
      &=\frac{4}{n}\Bigg(\left(\int_M \frac{1}{2}R_{g(t)}\varphi^2\, dV_{g(t)}\right)^2+ 2\left(\int_M \frac{1}{2}R_{g(t)}\varphi^2 \, dV_{g(t)}\right)\left(\int_M \alpha|\nabla\varphi|_{g(t)}^2\, dV_{g(t)}\right) \label{eq: usingcineq1}\\
      &\qquad\qquad+\frac{2}{\alpha}\left(\int_M\alpha|\nabla\varphi|_{g(t)}^2\, dV_{g(t)}\right)^2 \Bigg)\notag\\
      &\geq \frac{4}{n}\Bigg(\left(\int_M \frac{1}{2}R_{g(t)}\varphi^2\, dV_{g(t)}\right)^2+ 2\left(\int_M \frac{1}{2}R_{g(t)}\varphi^2 \, dV_{g(t)}\right)\left(\int_M \alpha|\nabla\varphi|_{g(t)}^2\, dV_{g(t)}\right)\label{eq: usingcineq2} \\
      &\qquad\qquad+\left(\int_M\alpha|\nabla\varphi|_{g(t)}^2\, dV_{g(t)}\right)^2 \Bigg)\notag\\
      &=\frac{4}{n}\left(\int_M \frac{1}{2}R_{g(t)}\varphi^2 + \alpha|\nabla\varphi|_{g(t)}^2\, dV_{g(t)}\right)^2 \\
      &=\frac{4}{n} {\Lambda}_\alpha^2(t).
    \end{align}
\end{proof}
\begin{cor}\label{cor: eigenvaluelowerbound}
     Fix $\alpha\in(0,2]$. Let $(M^n, g(t)), t\in[0,T)$ be a solution of Ricci flow on a closed connected Riemannian manifold $M^n$. Assume that ${\Lambda}_\alpha(t)$ is the first eigenvalue of  $-\alpha\Delta+\frac{1}{2}R$ and ${\Lambda}_\alpha(0)>0$, then
     \begin{equation}
        {\Lambda}_\alpha(t)\geq \frac{{\Lambda}_\alpha(0)}{1-\frac{4{\Lambda}_\alpha(0)}{n}t}.
     \end{equation}
\end{cor}
\begin{proof}
    By Theorem \ref{t: CaoResultintermsofotherPDE}, we have ${\Lambda}_\alpha(t)\geq{\Lambda}_\alpha(0)>0$. By Corollary \ref{cor: Eigenvalue ODE}, we have
    \begin{align*}
        \frac{d}{dt} \frac{1}{{\Lambda}_\alpha(t)} = -\frac{ \frac{d}{dt}{\Lambda}_\alpha(t)}{{\Lambda}_\alpha^2(t)} \leq -\frac{4}{n}.
    \end{align*}
    Now integrating from $0$ to $t$, we have
    \begin{align*}
        \frac{1}{{\Lambda}_\alpha(t)} \leq \frac{1}{{\Lambda}_\alpha(0)} - \frac{4}{n}t.
    \end{align*}
    Therefore, ${\Lambda}_\alpha(t)\geq \frac{{\Lambda}_\alpha(0)}{1-\frac{4{\Lambda}_\alpha(0)}{n}t}$.
\end{proof}

In \cite{BrayBrendleEichmairNevesAreaMinimizingProjectivePlanes}, Bray, Brendle, Eichmair, and Neves showed the following curvature-free bound for the evolution of $\mathscr{A}(M,g)$ under the Ricci flow.
\begin{prop}[\normalfont{\cite[Proposition 3.2]{BrayBrendleEichmairNevesAreaMinimizingProjectivePlanes}}]\label{prop: evolutionofA}
    Let $(M^3,g(t)), t\in[0,T)$ be a solution of Ricci flow on a closed connected Riemannian $3$-manifold. Moreover, we assume that $M$ contains an embedded projective plane. Then under Ricci flow we have
    \[
    \mathscr{A}(M,g(t))\geq \mathscr{A}(M,g(0))-8\pi t.
    \]
\end{prop}
In the following, we adapt the proof of \cite{BrayBrendleEichmairNevesAreaMinimizingProjectivePlanes} to the present setting.
\begin{prop}\label{prop: Eigenvalueupperbound}
     Assume $\alpha\in(0,2]$. Let $(M^3,g)$ be a closed connected Riemannian manifold. Assume there exists a positive function $w\in C^\infty(M)$ such that $-\alpha\Delta w+\frac{1}{2} Rw \geq \Lambda w>0.$ Assume $\mathscr{F}(M) \neq \emptyset$ and that $\mathscr{A}(M,g)=\frac{6\pi}{\Lambda}$. Now let $(M^3,g(t)),$ $ t\in[0,T)$, be a solution of Ricci flow on $M$ with $g(0)=g.$
    Then  
    \[
    \Lambda_\alpha(t)\leq\frac{\Lambda_\alpha(0)}{1-\frac{4\Lambda_\alpha(0)}{3}t}.
    \]
\end{prop}
\begin{proof}
   Since $-\alpha\Delta w+\frac{1}{2}Rw\geq \Lambda w>0$, the first eigenvalue $\Lambda_\alpha$ of $-\alpha\Delta +\frac{1}{2}R$ is positive and satisfies $\Lambda\leq \Lambda_\alpha(0)$. Theorem \ref{t: CaoResultintermsofotherPDE} implies that this positivity persists throughout the Ricci flow, $\Lambda_\alpha(t)>0$. Now, by Proposition \ref{prop: RP2Sys}, we have that
    \[
    \Lambda_\alpha(t)\mathscr{A}(M,g(t))\leq 6\pi.
    \]
    Combining this observation with Proposition \ref{prop: evolutionofA} yields
    \[
    \Lambda_\alpha(t)\left(\frac{6\pi}{\Lambda_\alpha(0)}-8\pi t\right)\leq \Lambda_\alpha(t)\left(\frac{6\pi}{\Lambda}-8\pi t\right)=\Lambda_\alpha(t)\left(\mathscr{A}(M,g(0)) - 8\pi t\right)\leq \Lambda_\alpha(t)\mathscr{A}(M,g(t))\leq 6\pi.
    \]
    Rearranging the above inequality, we obtain the desired conclusion $\Lambda_\alpha(t)\leq\frac{\Lambda_\alpha(0)}{1-\frac{4\Lambda_\alpha(0)}{3}t}$.
\end{proof}

\begin{prop}\label{prop: rigidityRP2sysspectralscalar}
      Fix $\alpha\in[0,2]$. Let $(M^3,g)$ be a closed connected Riemannian manifold. Assume there exists a positive function $w\in C^\infty(M)$ such that $-\alpha\Delta w+\frac{1}{2} R w \geq \Lambda w>0.$ Assume $\mathscr{F}(M) \neq \emptyset$ and that $\mathscr{A}(M,g)=\frac{6\pi}{\Lambda_\alpha}$, where $\Lambda_\alpha$ is the first eigenvalue of $-\alpha\Delta +\frac{1}{2} R.$ Then $(M,g)$ is isometric to $(\bR\bP^3, \frac{3}{\Lambda_\alpha} g_{rd})$.
\end{prop}
\begin{proof}
The case of $\alpha=0$ is the content of \cite{BrayBrendleEichmairNevesAreaMinimizingProjectivePlanes}, and so assume $\alpha\in(0,2]$. Since $-\alpha\Delta w+\frac{1}{2}Rw\geq \Lambda w>0$, the first eigenvalue $\Lambda_\alpha$ of $-\alpha\Delta +\frac{1}{2}R$ is positive. Let $\varphi(x,t)>0$ satisfy $-\alpha\Delta_{g(t)}\varphi+\frac{1}{2}R_{g(t)}\varphi=\Lambda_\alpha(t)\varphi$ and normalized so that $||\phi||_{L^2(g(t))}=1$. By Corollary \ref{cor: eigenvaluelowerbound} and Proposition \ref{prop: Eigenvalueupperbound}, we know that 
    \[
    \Lambda_\alpha(t)=\frac{\Lambda_\alpha(0)}{1-\frac{4\Lambda_\alpha(0)}{3}t}
    \]
    and so 
    \[
    \frac{d}{dt}\Lambda_\alpha(t)= \frac{4}{3}\Lambda^2_\alpha(t).
    \]
    Therefore, all the inequalities in the proof of Corollary \ref{cor: Eigenvalue ODE} are equalities. We claim that $\varphi$ is constant when $t=0$, and proceed in two cases.

\bigskip
    
    \noindent\underline{{\textsc{Case 1}}}: Assume $\alpha\in(0,2)$. Note that lines \eqref{eq: usingcineq1} and \eqref{eq: usingcineq2} are equalities. This implies
    \[
    \left(\frac{2}{\alpha}-1\right)\left(\int_M\alpha|\nabla\varphi|_{g(t)}^2\, dV_{g(t)}\right)^2 =0
    \]
    and so we conclude that $\int_M|\nabla\varphi|_{g(t)}^2\, dV_{g(t)}=0$, $|\nabla \varphi|_{g(t)}=0$, and $\varphi(x,t)$ is constant for each fixed $t$. 

\bigskip
    
    \noindent\underline{{\textsc{Case 2}}}: Assume $\alpha=2$. We note that, in particular, lines \eqref{eq: Forrigidty=1/4 (1)}, \eqref{eq: Forrigidty=1/4 (2)}, and \eqref{eq: Forrigidty=1/4 (3)} are equal and so we have
    \begin{align}\label{eq:case2eqs}
    \begin{split}
       &\int_M\left|\Ric_{g(t)}  -2\frac{\Hess_{g(t)}\varphi}{\varphi} + 2\frac{d\varphi\otimes d\varphi}{\varphi^2}\right|_{g(t)}^2\varphi^2\,dV_{g(t)} \\
       & =\frac{1}{3} \int_M \left(R_{g(t)} - 2\frac{\Delta_{g(t)}\varphi}{\varphi}+2\frac{|\nabla\varphi|_{g(t)}^2}{\varphi^2}\right)^2\varphi^2\, dV_{g(t)} \\
       &= \frac{1}{3} \left(\int_M \left(R_{g(t)} - 2\frac{\Delta_{g(t)}\varphi}{\varphi}+2\frac{|\nabla\varphi|_{g(t)}^2}{\varphi^2}\right)\varphi^2\, dV_{g(t)}\right)^2 \\
       &=\frac{4}{3}\Lambda_2^2(t).
    \end{split}
    \end{align}
    The second equality is the equality case for the H{\"o}lder inequality and so there are constants $C_t$ so that 
    \[
    R_{g(t)} - 2\frac{\Delta_{g(t)}\varphi}{\varphi}+2\frac{|\nabla\varphi|_{g(t)}^2}{\varphi^2} =C_t.
    \] 
   The final equality of \eqref{eq:case2eqs} implies $C_t=2\Lambda_2(t)$.
   In particular, for $t=0$ (recall $g(0)=g$) we have
   \[
        R - 2\frac{\Delta_{g}\varphi}{\varphi}+2\frac{|\nabla\varphi|_{g}^2}{\varphi^2}=2\Lambda_2(0)=R-4\frac{\Delta\varphi}{\varphi}.
   \]
   We now rearrange the above expression to see
   \[
   0=2\varphi\Delta\varphi + 2|\nabla \varphi|^2=\Delta\left(\varphi^2\right).
   \]
   Note we have just shown that $\varphi^2$ is a harmonic function on a closed connected manifold; therefore, $\varphi^2$ and $\varphi$ are constant functions.

Thus, in either case we have that $\varphi$ is constant when $t=0$. In particular, the eigenfunction equation implies
\[
R=R_{g(0)}=2\Lambda_\alpha(0)=2\Lambda_\alpha>0.
\]
and so $\inf_M R_{g(0)}\mathscr{A}(M,g(0))=2\Lambda_\alpha\cdot\frac{6\pi}{\Lambda_\alpha}=12\pi$. We may therefore apply the Bray--Brendle--Eichmair--Neves rigidity statement \cite[Theorem 1.2]{BrayBrendleEichmairNevesAreaMinimizingProjectivePlanes} to conclude that $(M,g)$ is isometric to \\ $\left(\bR\bP^3, \frac{3}{\Lambda_\alpha(0)}g_{rd}\right)$.
\end{proof}

\section{Geometric Inequalities for $\bS^1\times\bR\bP^3$}\label{s:geometricinequalitiesS1xRp3}

Before proceeding to the main arguments, we collect some facts about stable minimal hypersurfaces in Riemannian $\bS^1\times\bR\bP^3$'s with positive BiRicci curvature. 

\begin{prop}\label{p: existenceofRP3withspectralRicci}
     If $g$ is a Riemannian metric on $\bS^1\times \bR\bP^3$ such that $\BiRic\geq2$, then there exists an embedded stable minimal hypersurface $\Sigma\subset \bS^1\times\bR\bP^3$ such that $\Sigma$ is diffeomorphic to $\bR\bP^3$ and $(\Sigma, g|_\Sigma)$ has spectral Ricci curvature at least 2, i.e., for all $\psi\in C^\infty(\Sigma)$ we have
     \[
     \int_\Sigma |\nabla_\Sigma\psi|^2 + \lambda_{\Ric_\Sigma}\psi^2  \, dA \geq 2 \int_\Sigma \psi^2\, dA.
     \]
     Furthermore, $(\Sigma, g|_\Sigma)$ has positive spectral scalar curvature in the sense that for all $\psi\in C^\infty(\Sigma)$ we have
    \[
    \int_\Sigma \frac{3}{2}|\nabla_\Sigma\psi|^2 + \frac{1}{2}R_\Sigma\psi^2  \, dA\geq 3 \int_\Sigma \psi^2\, dA.
    \]
\end{prop}
\begin{proof}
       By classical existence and regularity results in geometric measure theory, there is an area-minimizing, smooth, two-sided, closed hypersurface $\Sigma^3\subset \bS^1\times\bR\bP^3$ with integer weights representing the class $[\bR\bP^3]\neq 0 \in H_3(\bS^1\times\bR\bP^3,\bZ).$  In fact, $\Sigma$ must be connected and the weights are equal to 1. To see this, note that path components of $\Sigma$ are homologically non-trivial and must each represent a multiple of $[\bR\bP^3]$ due to their orientability. By considering signed intersections with loops in $[S^1]\in H_1(\bS^1\times\bR\bP^3,\bZ)$, each component actually represents either $\pm[\bR\bP^3]$, and so there can only be one component. 
       
       Since $\Sigma$ is a stable two-sided minimal surface, it satisfies 
    \begin{equation}\label{eq: StabilityInBiRicciProp}
         \int_\Sigma |\nabla_\Sigma\psi|^2 - \left(\Ric(\nu,\nu)+|A|^2\right)\psi^2\, dA\geq 0
    \end{equation}
    for all $\psi\in C^\infty(\Sigma)$.
    Let $\{e_1,\ldots,e_{n-1},\nu\}$ be an orthonormal frame, where $\nu$ is a unit normal to $\Sigma$. Applying the Gauss--Codazzi equations and an application of the Cauchy--Schwarz on the symmetric traceless tensor $A$, in a manner similar to the Kato inequality, we see
    \begin{align*}
         \Ric_\Sigma(e_1,e_1) &= \Ric(e_1,e_1) - \sec(e_1,\nu)+HA(e_1,e_1)-\sum_{j=1}^{n-1} A(e_1,e_j)^2\\
         &= \BiRic(e_1,\nu) - \Ric(\nu,\nu)-\sum_{j=1}^{n-1} A(e_1,e_j)^2\\
         &\geq \BiRic(e_1,\nu)-\left(\Ric(\nu,\nu)+\frac{n-2}{n-1}|A|^2\right)\\
         &\geq2-\left(\Ric(\nu,\nu)+\frac{n-2}{n-1}|A|^2\right).
    \end{align*}
    This implies that 
    \[
    \lambda_{\Ric_\Sigma}(p) :=  \inf_{v\in T_pM, |v|=1} \Ric_\Sigma(v,v)\geq 2-\left(\Ric(\nu,\nu)+\frac{n-2}{n-1}|A|^2\right) \geq 2-(\Ric(\nu,\nu)+|A|^2).
    \]
    Now, plugging this into \eqref{eq: StabilityInBiRicciProp} and rearranging we have
    \[
     \int_\Sigma |\nabla_\Sigma\psi|^2+\lambda_{\Ric_\Sigma}\psi^2\, dA\geq 2\int_\Sigma\psi^2\, dA.
     \]
   Therefore, $\Sigma$ has positive spectral Ricci curvature and we may apply \cite[Theorem 1]{AntonelliXuNewSpectralBishopGromov} to see that $\pi_1(\Sigma)$ is finite. Now, note that $R_\Sigma\geq 3\lambda_{\Ric_\Sigma}$ and so 
    \[
    \int_\Sigma \frac{3}{2}|\nabla_\Sigma\psi|^2 + \frac{1}{2}R_\Sigma\psi^2  \, dA \geq 3 \int_\Sigma \psi^2\, dA,
    \]
    for all $\psi$, and so $\Sigma$ has positive spectral scalar curvature. 
       Notice that this implies that the conformal Laplacian of $(\Sigma, g|_\Sigma)$ has positive first eigenvalue and so $\Sigma$ admits a metric with positive scalar curvature. By the work of Perelman \cite{PerelmanRicciFlowwithSurgery, PerelmanFiniteExtinction, PerelmanEntropyformula}, we know that $\Sigma$ is  diffeomorphic to a connected sum of the form
\[
\bS^3\#\left(\#_{j=1}^J \bS^3/\Gamma_j\right) \# \left(\#_{k=1}^K \bS^2 \times \bS^1\right),
\]
where each $\Gamma_j$ is a nontrivial finite subgroup of $\mathrm{SO}(4)$ acting freely on $\bS^3$. As $\pi_1(\Sigma)$ is finite, we conclude that $\Sigma$ is diffeomorphic to $\bS^3/\Gamma$ for some $\Gamma$. Finally, by Lemma \ref{lem: topologicallemma}, we know that $\Sigma$ is diffeomorphic to $\bR\bP^3$.

\end{proof}

\subsection{The volume, area, and systole inequalities}

\begin{cor}\label{c: RP3volinequality}
     If $g$ is a Riemannian metric on $\bS^1\times \bR\bP^3$ such that $\BiRic\geq2$, then 
      \begin{equation}\label{eq:sec6intromaincor}
         \inf\{|N^3|\;\vert\; N^3\subset \bS^1\times \bR\bP^3\text{ is an embedded }\bR\bP^3 \}\leq \pi^2.
    \end{equation}
    Furthermore, if equality is achieved in \eqref{eq:sec6intromaincor}, then there exists an embedded stable minimal hypersurface $\Sigma$ such that $(\Sigma,g|_\Sigma)$ is isometric to $(\bR\bP^3,g_{rd})$.
\end{cor}
\begin{proof}
    By Proposition \ref{p: existenceofRP3withspectralRicci}, there exists an embedded stable minimal hypersurface $\Sigma\subset \bS^1\times\bR\bP^3$ such that $\Sigma$ is diffeomorphic to $\bR\bP^3$ and $(\Sigma, g|_\Sigma)$ has positive spectral Ricci curvature, i.e., for all $\psi\in C^\infty(\Sigma)$ we have
     \[
     \int_\Sigma |\nabla_\Sigma\psi|^2 + \lambda_{\Ric_\Sigma}\psi^2 \, dA\geq 2 \int_\Sigma \psi^2\, dA.
     \]
      Now, consider the universal cover $p:\bS^3\to \bR\bP^3$ and the Riemannian manifold $(\bS^3, p^*g)$.
     Thus, by the spectral Bishop-Gromov volume comparison \cite[Theorem 1]{AntonelliXuNewSpectralBishopGromov}, $|\bS^3|_{p^*g}\leq 2\pi^2$. Since $p$ is a 2:1 cover, we see
     \[
      \inf\{|N^3|\;\vert\; N^3\subset \bS^1\times \bR\bP^3\text{ is an embedded }\bR\bP^3 \}\leq |\Sigma| =\frac{1}{2}|\bS^3|_{p^*g}\leq  \pi^2.
     \]
     Furthermore, if we have equality in \eqref{eq:sec6intromaincor}, then we have equality in the string of inequalities above. Thus, $|\bS^3|_{p^*g}= 2\pi^2$ and so by the rigidity statement of \cite[Theorem 1]{AntonelliXuNewSpectralBishopGromov}, we have that $(\bS^3,p^*g)$ is isometric to $(\bS^3,g)$. This implies $(\Sigma,g|_\Sigma)$ is isometric $(\bR\bP^3,g_{rd})$.
\end{proof}

\begin{cor}\label{c: AreaRP2inequality}
     If $g$ is a Riemannian metric on $\bS^1\times \bR\bP^3$ such that $\BiRic\geq2$, then 
    \begin{equation}\label{eq:sec6mainthem}
        {\mathscr{A}}(\bS^1\times\bR\bP^3,g)\leq 2\pi.
    \end{equation}
    Furthermore, if equality is achieved in \eqref{eq:sec6mainthem}, then there exists an embedded stable minimal hypersurface $\Sigma$ such that $(\Sigma,g|_\Sigma)$ is isometric $(\bR\bP^3,g_{rd})$.
\end{cor}
\begin{proof}
    By Proposition \ref{p: existenceofRP3withspectralRicci}, there exists an embedded hypersurface $\Sigma\subset \bS^1\times\bR\bP^3$ such that $\Sigma$ is diffeomorphic to $\bR\bP^3$ and $(\Sigma, g|_\Sigma)$ has spectral scalar curvature at least 3, i.e., for all $\psi\in C^\infty(\Sigma)$ we have
      \[
    \int_\Sigma \frac{3}{2}|\nabla_\Sigma\psi|^2 + \frac{1}{2}R_\Sigma\psi^2  \, dA \geq 3 \int_\Sigma \psi^2\, dA.
    \]
     Note, $\Sigma$ contains an embedded homologically nontrivial $\bR\bP^2$.  By applying Proposition \ref{prop: RP2Sys}, we conclude that $\mathscr{A}(\Sigma,g|_\Sigma)\leq 2\pi$. Finally, we have
    \[
    \mathscr{A}(\bS^1\times\bR\bP^3,g)\leq \mathscr{A}(\Sigma,g|_\Sigma)\leq 2\pi.
    \]
     Furthermore, if we have equality in \eqref{eq:sec6mainthem}, then we have equality in the string of inequalities above. Thus, $\mathscr{A}(\Sigma,g|_\Sigma)=2\pi$, we also have $(\Sigma^3,g|_\Sigma)$ satisfies the hypotheses of Proposition \ref{prop: rigidityRP2sysspectralscalar} and so we conclude $(\Sigma^3,g|_\Sigma)$ is isometric to $(\bR\bP^3, g_{rd})$.
    \end{proof}

\begin{cor}\label{c: systoleinequality}
     If $g$ is a Riemannian metric on $\bS^1\times \bR\bP^3$ such that $\BiRic\geq2$, then 
    \begin{equation}\label{eq:sec6mainthem2}
        {\mathrm{sys}}(\bS^1\times\bR\bP^3,g)\leq \pi.
    \end{equation}
        Furthermore, if equality is achieved in \eqref{eq:sec6mainthem2}, then there exists an embedded stable minimal hypersurface $\Sigma$ such that $(\Sigma,g|_\Sigma)$ is isometric $(\bR\bP^3,g_{rd})$.
\end{cor}
\begin{proof}
    By Proposition \ref{p: existenceofRP3withspectralRicci}, there exists an embedded hypersurface $\iota: \Sigma\to\bS^1\times\bR\bP^3$ such that $\Sigma$ is diffeomorphic to $\bR\bP^3$ and $(\Sigma, g|_\Sigma)$ has positive spectral scalar curvature, i.e., for all $\psi\in C^\infty(\Sigma)$ we have
      \[
    \int_\Sigma \frac{3}{2}|\nabla_\Sigma\psi|^2 + \frac{1}{2}R_\Sigma\psi^2  \, dA\geq 3 \int_\Sigma \psi^2\, dA.
    \]
    Also notice that $\iota_*:\pi_1(\Sigma)\to\pi_1(\bS^1\times\bR\bP^3)$ is injective. Indeed, if this was not the case, $\ker(\iota_*) = \bZ_2$ and $\iota_*$ is the trivial map. Therefore, there exists a lift $\tilde{\iota}:\Sigma \to \bR \times\bS^3$ and $\tilde{\iota}$ is an embedding. As $\tilde{\iota}(\bR\bP^3)$ is compact, we may cap off the ends of $\bR \times\bS^3$ to obtain an embedding $\hat{\iota}:\Sigma\to\bS^4$, contradicting \cite[Theorem 10.12]{BredonTopologyGeometry}.

    Next, note that $\Sigma$ contains an embedded $\bR\bP^2$.  By applying Proposition \ref{prop: RP2Sys}, we conclude that $\mathscr{A}(\Sigma,g|_\Sigma)\leq 2\pi$.
    By Lemma \ref{lem: pi1systolicinequality} and the injectivity of $\iota_*$,
    \begin{equation}\label{eq:pusinequality}
   0<\frac{2}{\pi}\mathrm{sys}(\bS^1\times\bR\bP^3)^2 \leq\frac{2}{\pi}\mathrm{sys}(\Sigma,g|_\Sigma)^2\leq \mathscr{A}(\Sigma,g|_\Sigma)\leq 2\pi.
    \end{equation}
    Furthermore, if we have equality in \eqref{eq:sec6mainthem2}, then we have equality in the string of inequalities above. Thus, $\mathscr{A}(\Sigma,g|_\Sigma)=2\pi$, we also have $(\Sigma^3,g|_\Sigma)$ satisfies the hypotheses of Proposition \ref{prop: rigidityRP2sysspectralscalar} and so we conclude $(\Sigma^3,g|_\Sigma)\cong(\bR\bP^3, g_{rd})$.
\end{proof}

\subsection{Metric splitting and the proofs of Theorem \ref{t:mainrp^3}, Theorem \ref{t:systole}, and Theorem \ref{t:3systole}}

Now we will prove the splitting result for the equality case of  \eqref{eq:sec6mainthem} and \eqref{eq:sec6mainthem2}. It will be convenient to establish Theorem \ref{t:mainrp^3} and Theorem \ref{t:systole} simultaneously.

\begin{proof}[Proofs of Theorem \ref{t:mainrp^3} and Theorem \ref{t:systole}]
The inequalities of Theorem \ref{t:mainrp^3} and Theorem \ref{t:systole} are shown in Corollary \ref{c: AreaRP2inequality} and Corollary \ref{c: systoleinequality}, respectively. To prove the theorems, it remains to show that if either of the following equalities holds
    \begin{equation}\label{eq: Rp2equality}
        {\mathscr{A}}(\bS^1\times\bR\bP^3,g)= 2\pi,
    \end{equation}
    \begin{equation}\label{eq: systolicequality}
        {\mathrm{sys}}(\bS^1\times\bR\bP^3,g)= \pi,
    \end{equation}
then there is a cover of $(\bS^1\times \bR\bP^3,g)$ that is isometric to the product $\mathbb{R}\times\bR\bP^3$ where $\bR\bP^3$ is equipped with the metric of constant curvature 1.
By Corollaries \ref{c: systoleinequality} and \ref{c: AreaRP2inequality}, there exists an embedded stable minimal hypersurface $\Sigma\subset \bS^1\times\bR\bP^3$ such that $(\Sigma,g|_\Sigma)$ is isometric $(\bR\bP^3,g_{rd})$. We will now proceed in seven claims. 
    
    \bigskip
    
     \noindent\underline{{\hypertarget{Claim 1}{\textsc{Claim 1}}}}: $\Sigma$ is totally geodesic and at each point on $\Sigma$ we have $\Ric(\nu,\nu)=0$.
    \begin{proof}
        As $(\Sigma^3,g|_\Sigma)\cong(\bR\bP^3, g_{rd})$, we have by the Gauss--Codazzi equations that
    \begin{align*}
        2= \Ric_\Sigma(e_1,e_1) &= \Ric(e_1,e_1) - \sec_M(e_1,\nu)+HA(e_1,e_1)-\sum_{i=1}^{3} A(e_1,e_i)^2\\
         &= \BiRic_M(e_1,\nu) - \Ric(\nu,\nu)-\sum_{i=1}^{3} A(e_1,e_i)^2\\
         &\geq \BiRic(e_1,\nu)-\left(\Ric(\nu,\nu)+\frac{2}{3}|A|^2\right)\\
         &\geq2-\left(\Ric(\nu,\nu)+\frac{2}{3}|A|^2\right),
    \end{align*}
    where the first inequality is due to an application of Cauchy--Schwarz on the symmetric traceless tensor $A$, in a manner similar to the refined Kato inequality.
    Therefore,
    \begin{equation}\label{eq: positivityRic+A}
        \Ric(\nu,\nu) + |A|^2 \geq \frac{1}{3}|A|^2\geq 0.
    \end{equation}
    Since $\Sigma$ is a stable minimal surface, we may choose $\psi=1$ in the stability inequality to find
    \[
    \int_\Sigma \Ric(\nu,\nu) + |A|^2 \leq 0.
    \]
    Combined with the fact that the integrand is nonnegative, we first conclude that $\Ric(\nu,\nu) + |A|^2=0$ and subsequently, by \eqref{eq: positivityRic+A}, we conclude $|A|^2=0$ and hence $\Ric(\nu,\nu)=0$.
    \end{proof}
    
   \bigskip
   
     \noindent\underline{{\hypertarget{Claim 2}{\textsc{Claim 2}}}}: There exists $\eps>0$ and a smooth function $w:\Sigma\times (-\eps,\eps)\to \bR$ such that
    \begin{enumerate}
        \item For all $x\in\Sigma$,
        \[
        w(x,0)=0, \qquad \left.\frac{\partial w}{\partial t} (x,t)\right|_{t=0}=1.
        \]
        \item For all $t\in(-\eps,\eps)$,
        \[
        \int_\Sigma (w(x,t)-t)\, dA=0.
        \]
        \item  For all $t\in(-\eps,\eps),$
        \[
        F_t:\Sigma\to M, \qquad F_t(x)=\exp_x(w(x,t)\nu(x)),
        \]
        where $\nu$ is the unit normal to $\Sigma$, is a smooth embedding, and 
        \[
        \Sigma_t:=F_t(\Sigma)=\{\exp_x(w(x,t)\nu(x)):x\in\Sigma\}
        \]
        has constant mean curvature. Moreover, $\{\Sigma_t\}_{\{-\eps<t<\eps\}}$ is a local foliation.
    \end{enumerate}
    \begin{proof}
       Let $\nu$ be the unit normal to $\Sigma$. Consider the map
        \[
        \Psi:C^{2,\alpha}(\Sigma)\to \mathring{C}^\alpha(\Sigma)\times\bR \qquad \Psi(f)=\left(H_f-\fint_\Sigma H_f\,dA, \fint_\Sigma f \,dA\right),
        \]
        where $H_f$ is the mean curvature $\{\exp_x(f(p)\nu(p)):p\in\Sigma\}$ and 
        \[\mathring{C}^\alpha(\Sigma)=\left\{h\in C^\alpha(\Sigma) {\Big{|}} \int_\Sigma h \,dA =0\right\}.
        \]
        By \hyperlink{Claim 1}{\textsc{Claim 1}}, it is clear that the linearization of $\Psi$ at $w=0$ is
        \[
        D\Psi|_0: C^{2\alpha}(\Sigma) \to \mathring{C}^\alpha(\Sigma)\times\bR \qquad D\Psi|_0(w)=\left(-\Delta_\Sigma w, \fint_\Sigma w \,dV\right)
        \]
        and that $D\Psi|_0$ is invertible. Therefore, by the inverse function theorem, there is a neighborhood of $(0,0)$ such that $\Psi$ is a smooth diffeomorphism and so for $\eps_1>0$ small enough we define the smooth functions
        \[
        w_t:\Sigma\to \bR, \qquad w_t:=\Psi^{-1}(0,t)
        \]
        for all $t\in(-\eps_1,\eps_1).$
        Now, we record some immediate properties of $w_t$.
        \begin{enumerate}
            \item $w_0=0$ and $\left.\frac{\partial}{\partial t}\right|_{t=0} w_t=1$.
            \item $\fint_\Sigma w_t\, dV=t$.
            \item $\Sigma_t=\{\exp_x(w(x,t)\nu(x)):x\in\Sigma\}$ has constant mean curvature.
        \end{enumerate}
       Since $\left.\frac{\partial}{\partial t}\right|_{t=0} w_t=1$, we see if we choose $\eps_2<\eps_1$, then the speed $\partial_tw_t>0$ for all $p\in\Sigma$ and $t\in(-\eps_2,\eps_2)$. It follows that we may choose $\eps<\eps_2$, so that 
       \[
       F:\Sigma\times(-\eps,\eps)\to M, \qquad F(x,t):=F_t(x)=\exp_x(w(x,t)\nu(x))
       \]
       is a smooth embedding and $\{\Sigma_t\}_{\{-\eps<t<\eps\}}$ is a local foliation.
    \end{proof}

    \bigskip

For each $t\in (-\eps,\eps)$,  let $g_t=F_t^*g$, $\nu_t$ be the unit normal of $\Sigma_t:=F_t(\Sigma)$, $A_t$ be the second fundamental form of $\Sigma_t$, and $H_t$ be the mean curvature of $\Sigma_t$, which we consider as functions on $\Sigma$ by pulling back with $F_t$. Also, define the smooth function
\[
\rho_t:\Sigma\to \bR, \qquad \rho_t(p):=\left\langle \nu_t(p), \frac{\partial F}{\partial t} (p,t)\right\rangle.
\]
We note that $\rho_0\equiv 1$ so by decreasing $\eps$, we may assume for all $p\in\Sigma$ and $t\in(-\eps,\eps)$ that $\rho_t(p)>0.$

  \bigskip  

  \noindent\underline{{\hypertarget{Claim 3}{\textsc{Claim 3}}}}:  For all $t\in(-\eps, \eps)$, the first eigenvalue of the Jacobi operator 
 \[
J_t:= -\Delta_{g_t} - \left(\Ric(\nu_t,\nu_t)+|A_t|^2\right)
 \]is nonpositive.
\begin{proof}
    Let $\Lambda_t$ be the first eigenvalue of the operator $-\frac{3}{2}\Delta_{g_t}+\frac{1}{2}R_{g_t}$. Now, as $\Sigma_t$ is diffeomorphic to $\bR\bP^3$, it contains an $\bR\bP^2$ and is embedded in $\bS^1\times \bR\bP^3$. Consequently, we have
    \[
    2\pi \leq \mathscr{A}(\Sigma, g_t)  \leq \frac{6\pi}{\Lambda_t},
    \]
    which requires the use of Pu's inequality  \eqref{eq:pusinequality} if we are in the case where \eqref{eq: systolicequality} holds. We conclude that $\Lambda_t\leq 3$. Let $e_1$ be the unit eigenvector such that $\Ric(e_1,e_1)=\lambda_{\Ric_{(\Sigma,g_t)}}$ and estimate using Cauchy-Schwartz
    \begin{equation}\label{eq: biricci computation}
\begin{split}
    \left(\Ric(\nu_t,\nu_t) +|A_t|^2\right) +\lambda_{\Ric_{(\Sigma,g_t)}} &= \BiRic(\nu_t,e_1)+|A_t|^2-\sum_{j=1}^3A_t(e_1,e_j)^2 + H_tA_t(e_1,e_1)\\
    &\geq \BiRic(p) + \big{|} A_t|_{e_1^\perp}\big{|}^2+H_t A_t(e_1,e_1)\\
    &\geq \BiRic(p) +\frac{1}{2}(H_t-A_t(e_1,e_1))^2+H_tA_t(e_1,e_1)\\
    &\geq 2+ \frac{1}{2}H_t^2+ \frac{1}{2}\left(A_t(e_1,e_1)\right)^2\\
    &\geq 2.
\end{split}
    \end{equation}
    Therefore, for any $u\in C^\infty(\Sigma)$ such that $\int_\Sigma u \,dA_{g_t}=0$, we may estimate
    \begin{align*}
        \frac{\int_\Sigma \frac{3}{2}|\nabla u|_{g_t}^2 + \frac{1}{2} R_{g_t} u^2\, dA_{g_t}}{\int_\Sigma u^2 \,dA_{g_t}} &\geq \frac{\int_\Sigma \frac{3}{2}|\nabla u|_{g_t}^2 +\frac{3}{2}\lambda_{\Ric_{(\Sigma,g_t)}}u^2\, dA_{g_t}}{\int_\Sigma u^2 \,dA_{g_t}} \\
        &\geq 3 + \frac{3}{2}\frac{\int_\Sigma |\nabla u|_{g_t}^2  -\left(\Ric(\nu,\nu) + |A_{t}|^2\right) u^2\, dA_{g_t}}{\int_\Sigma u^2 \,dA_{g_t}}.
    \end{align*}
    Taking the infimum over $u$, we obtain $\Lambda_t\geq 3 + \frac{3}{2}\lambda_1(J_t)$. We conclude the first eigenvalue of $J_t$ satisfies $\lambda_1(J_t)\leq 0$.
\end{proof}

\bigskip

 \noindent\underline{{\hypertarget{Claim 4}{\textsc{Claim 4}}}}: For all $t\in(-\eps,\eps)$, we have 
\[
|\Sigma_t|_g=|\Sigma|_g=\pi^2.
\]
\begin{proof}
    We note that the speed $\rho_t$ satisfies the equation
    \[
    J_t\rho_t=\frac{d}{dt}H_t
    \]
    since $\Sigma_t$ has constant mean curvature. Let $\phi_t$ be a positive principal eigenfunction of $J_t$. We compute
    \[
    \lambda_1(J_t)\int_\Sigma \rho_t\phi_t\, dA_{g_t} = \int_\Sigma \rho_tJ_t\phi_t\,dA_{g_t} = \int_\Sigma \phi_tJ_t\rho_t\,dA_{g_t} = \left(\frac{d}{dt}H_t\right)\cdot \int_\Sigma \phi_t \, dA_{g_t}.
    \]
    Since $ \lambda_1(J_t)\leq 0$ by  \hyperlink{Claim 3}{\textsc{Claim 3}}, we conclude that $\frac{d}{dt}H_t\leq 0$.

    Now, as $H_0=0$ we have
    \begin{equation}\label{eq: MeanCurvSign}
        H_t\geq 0 \text{ for } t\in(-\eps,0],\quad\quad H_t\leq 0 \text{ for } t\in[0,\eps).
    \end{equation}
    On the other hand,
    \[
    \frac{d}{dt}|\Sigma_t|_g = H_t\int_\Sigma \rho_t\, dA_{g_t}.
    \]
    Combining this fact with $\rho_t>0$ and \eqref{eq: MeanCurvSign}, it follows that $|\Sigma_t|\leq |\Sigma_0|=|\Sigma|$ for all $t\in(-\eps,\eps)$.
    The opposite inequality $|\Sigma|_g\leq |\Sigma_t|_g$ holds since $\Sigma_t$ is homologous to $\Sigma$ and $\Sigma$ is a volume minimizer in its homology class. Therefore, $|\Sigma_t|_g=|\Sigma|_g=\pi^2$ for all $t\in(-\eps,\eps).$
\end{proof}

\bigskip

 \noindent\underline{{\hypertarget{Claim 5}{\textsc{Claim 5}}}}: For all $t\in(-\eps,\eps)$,
\[
(\Sigma_t,g)\cong (\bR\bP^3, g_{rd}), \text{ } \Ric(\nu_t,\nu_t)=0, \text{ and } A_t=0.
\]
Furthermore, $\rho_t$ is constant on $\Sigma_t$.

\begin{proof}
    By \hyperlink{Claim 4}{\textsc{Claim 4}}, $\Sigma_t$ is homologically volume minimizing for all $t\in(-\epsilon,\epsilon)$ and so $\lambda_1(J_t)\geq 0$. Using \hyperlink{Claim 3}{\textsc{Claim 3}}, we then conclude $3\geq\Lambda_t\geq 3+\frac{3}{2}\lambda_1(J_t)\geq 3$, which then allows us to apply Proposition \ref{prop: rigidityRP2sysspectralscalar} to find $(\Sigma_t,g)\cong (\bR\bP^3, g_{rd})$. Repeating the proof of \hyperlink{Claim 1}{\textsc{Claim 1}} gives $\Ric(\nu_t,\nu_t)=0$ and $A_t=0$.
    Since $|\Sigma_t|_g$ is constant in $t$, the first variation of $|\Sigma_t|_g$ shows that $H_t=0$. Finally, we use the fact that $J_t\rho_t=\frac{d}{dt}H_t$ to see   $\Delta_{g_t}\rho_t=0$, and hence $\rho_t$ is constant using the connectivity of $\Sigma_t$.
\end{proof}

\bigskip

 \noindent\underline{{\hypertarget{Claim 6}{\textsc{Claim 6}}}}: A neighborhood of $\Sigma$ is isometric to a Riemannian product.
\begin{proof}
    We proceed by showing that $\nu_t$ is parallel. Let $\{ x^i\}_{i=1}^3$, be local coordinates on $\Sigma$. By \hyperlink{Claim 5}{\textsc{Claim 5}}, $\rho_t$ is constant and we can compute
    \begin{align*}
        &\left\langle \nabla_{\frac{\partial F_t }{\partial x^i}} \nu_t, \frac{\partial F_t }{\partial t} \right\rangle - \left\langle \nabla_{\frac{\partial F_t }{\partial t}} \nu_t, \frac{\partial F_t }{\partial x^i} \right\rangle \\
        &\qquad =\frac{\partial }{\partial x^i} \left\langle \nu_t, \frac{\partial F_t }{\partial t} \right\rangle   - \frac{\partial }{\partial t} \left\langle  \nu_t, \frac{\partial F_t }{\partial x^i} \right\rangle \\
        &\qquad = \frac{\partial }{\partial x^i}\rho_t(p) -0 =0,
    \end{align*}
    where we have used the fact that mixed partial derivatives commute.
    Similarly,
    \begin{align*}
        &\left\langle \nabla_{\frac{\partial F_t }{\partial x^i}} \nu_t, \frac{\partial F_t }{\partial x^j} \right\rangle - \left\langle \nabla_{\frac{\partial F_t }{\partial x^j}} \nu_t, \frac{\partial F_t }{\partial x^i} \right\rangle \\
        &\qquad =\frac{\partial }{\partial x^i} \left\langle \nu_t, \frac{\partial F_t }{\partial x^j} \right\rangle   - \frac{\partial }{\partial x^j} \left\langle  \nu_t, \frac{\partial F_t }{\partial x^i} \right\rangle \\
        &\qquad = 0 -0 =0.
    \end{align*}
    Combining these computations shows that 
    \[
    \left\langle \nabla_{\frac{\partial F_t }{\partial x_i}} \nu_t, V\right\rangle - \left\langle \nabla_V \nu_t, \frac{\partial F_t }{\partial x_i} \right\rangle =0.
    \]
    for all vectors $V$.
    In particular, 
    \[
    \left\langle \nabla_{\frac{\partial F_t }{\partial x_i}} \nu_t, \nu_t\right\rangle - \left\langle \nabla_{\nu_t} \nu_t, \frac{\partial F_t }{\partial x_i} \right\rangle=0.
    \]
    As $\nu_t$ has unit length, this equation shows $\nabla_{\nu_t} \nu_t=0$. On the other hand, by \hyperlink{Claim 5}{\textsc{Claim 5}}, $\Sigma_t$ is totally geodesic and so $\nabla_{\frac{\partial F_t}{\partial x_i}} \nu_t = 0$. We conclude that $\nu_t$ is parallel and so a neighborhood of $\Sigma$ is isometric to the product $(\bR\bP^3,g_{rd})\times (-\eps,\eps)$.
\end{proof}

\bigskip

 \noindent\underline{{\hypertarget{Claim 7}{\textsc{Claim 7}}}}: The map 
\[
\Phi: (\bR\bP^3\times\mathbb{R}, g_{rd} + ds^2)  \to (\bR\bP^3\times\bS^1, g), \qquad \Phi(x,s)=\exp_x(s\nu(x))
\]
is a local isometry.
\begin{proof}
    We will first show that $\Phi|_{\Sigma \times [0,\infty)}$ is a local isometry. 

    Suppose not, and let $\tau$ be the largest nonnegative real number such that $\Phi|_{\Sigma \times [0,\tau]}$ is a local isometry. \hyperlink{Claim 6}{\textsc{Claim 6}} implies $\tau>0$. Now define 
    \[
    \tilde{f}: \Sigma \to M, \qquad \tilde{f}(p)=\Phi(p,\tau).
    \]
    Since $\left|\tilde{f}\left(\bR\bP^3\right)\right|_{g}=|\Sigma|_g$ and $\tilde{f}\left(\bR\bP^3\right)$ is homologous to $\Sigma$, $\tilde{f}\left(\bR\bP^3\right)$ is volume minimizing. Repeating the proof of \hyperlink{Claim 6}{\textsc{Claim 6}} shows that $\tilde{f}\left(\bR\bP^3\right)$ has a neighborhood isometric to a Riemannian product. Hence, for $\delta>0$ small enough $\Phi_{\Sigma\times [0,\tau+\delta)}$ is a local isometry, which contradicts the maximality of $\tau$. An analogous argument shows that $\Phi_{\Sigma\times (-\infty,0]}$ is a local isometry.
\end{proof}

As the domain of $\Phi$ is complete and connected and the target of $\Phi$ is connected, we conclude that $\Phi$ is a Riemannian cover.
\end{proof}

Now we will prove the splitting result for the case of equality for \eqref{eq:sec6intromaincor}, establishing Theorem \ref{t:3systole}.

\begin{proof}[Proof of Theorem \ref{t:3systole}]
    The inequality was shown in Corollary \ref{c: RP3volinequality}. Now assume that 
    \begin{equation}\label{eq: Rp3equality}
    \inf\{|N^3|\;\big{\vert}\; N^3\subset \bS^1\times \bR\bP^3\text{ is an embedded }\bR\bP^3 \}= \pi^2.
    \end{equation}
    By Corollary \ref{c: RP3volinequality}, this implies that there exists an embedded stable minimal hypersurface $\Sigma\subset \bS^1\times\bR\bP^3$ such that $(\Sigma,g|_\Sigma)$ is isometric $(\bR\bP^3,g_{rd})$. We will now proceed analogously to the above proofs of Theorem \ref{t:mainrp^3} and Theorem \ref{t:systole}. In fact, we follow the same proof, only replacing \hyperlink{Claim 3}{\textsc{Claim 3}}, \hyperlink{Claim 4}{\textsc{Claim 4}}, and \hyperlink{Claim 5}{\textsc{Claim 5}} with the following claims.
 
\bigskip
 
 \noindent\underline{{\hypertarget{Claim $(3\, \&\, 4)^\prime$}{\textsc{Claim $(3\, \&\, 4)^\prime$}}}}: For all $t\in(-\eps,\eps)$, $|\Sigma_t|=|\Sigma|_g=\pi^2$.

\begin{proof}
    Let $e_1$ be the unit eigenvector such that $\Ric(e_1,e_1)=\lambda_{\Ric_{(\Sigma,g_t)}}$ and compute
    \begin{equation}\label{eq: biricci computation}
\begin{split}
    \left(\Ric(\nu_t,\nu_t) +|A_t|^2\right) +\lambda_{\Ric_{(\Sigma,g_t)}} &= \BiRic(\nu_t,e_1)+|A_t|^2-\sum_{j=1}^3A_t(e_1,e_j)^2 + H_tA_t(e_1,e_1)\\
    &\geq \BiRic(p) +\frac{1}{2}(H_t-A_t(e_1,e_1))^2+H_tA_t(e_1,e_1)\\
    &\geq 2+ \frac{1}{2}H_t^2+ \frac{1}{2}\left(A_t(e_1,e_1)\right)^2\\
    &\geq 2 + \frac{1}{2}H_t^2.
\end{split}
\end{equation}
We note that $\rho_t$ satisfies $J_t\rho_t:=-\Delta_{g_t}\rho_t - (\Ric(\nu_t,\nu_t)+|A_t|^2)\rho_t=\frac{d}{dt}H_t$. Therefore,
\begin{equation}\label{e:claim34'specineq}
-\Delta_{g_t}\rho_t + \lambda_{\Ric_{(\Sigma,g_t)}}\rho_t \geq J_t\rho_t + \left(2+\frac{1}{2}H_t^2\right)\rho_t \geq \frac{d}{dt}H_t + \left(2+\frac{1}{2}H_t^2\right)\rho_t \geq  \frac{d}{dt}H_t + 2\rho_t .
\end{equation}

Now, for the sake of contradiction, assume that $\frac{d}{dt}H_t>0$ on $\Sigma_t$ for some $t\in(-\epsilon,\epsilon)$. 
Combined with \eqref{e:claim34'specineq}, this implies that $-\Delta_{g_t}\rho_t+\lambda_{\Ric_{(\Sigma,g_t)}}\rho_t\geq 2(1+c)\rho_t$ for some $c>0$.
Therefore, by the volume estimate \cite[Theorem 1]{AntonelliXuNewSpectralBishopGromov} and the fact $\Sigma\cong \bR\bP^3$, we have $|\Sigma|_{g_t}\leq (1+c)^{-\frac{3}{2}}\pi^2 < \pi^2$. This is a contradiction, and since $H_t$ is constant on $\Sigma_t$, we conclude $\frac{d}{dt}H_t\leq0$ for all $t\in(-\epsilon,\epsilon)$.

 Now, as $H_0=0$ we have
    \begin{equation}\label{eq: MeanCurvSign2}
        H_t\geq 0 \text{ for } t\in(-\eps,0],\quad\quad H_t\leq 0 \text{ for } t\in[0,\eps).
    \end{equation}
    On the other hand,
    \[
    \frac{d}{dt}|\Sigma_t|_g = H_t\int_\Sigma \rho_t\, dA_{g_t}.
    \]
    Combining this fact with $\rho_t>0$ and \eqref{eq: MeanCurvSign2}, it follows that $|\Sigma_t|\leq |\Sigma_0|=|\Sigma|$ for all $t\in(-\eps,\eps)$.
    Finally, the opposite inequality $|\Sigma|_g\leq |\Sigma_t|_g$ holds since $\Sigma_t$ is homologous to $\Sigma$ and $\Sigma$ is a volume minimizer in its homology class. Therefore, $|\Sigma_t|_g=|\Sigma|_g=\pi^2$ for all $t\in(-\eps,\eps).$
\end{proof}

 \noindent\underline{{\hypertarget{Claim $5^\prime$}{\textsc{Claim $5^\prime$}}}}: For all $t\in(-\eps,\eps)$,
\[
(\Sigma_t,g)\cong (\bR\bP^3, g_{rd}), \text{ } \Ric(\nu_t,\nu_t)=0, \text{ and } A_t=0.
\]
Furthermore, $\rho_t$ is constant on $\Sigma_t$.
\begin{proof}
    This is nearly identical to the proof of \hyperlink{Claim 5}{\textsc{Claim 5}}, except instead of appealing to Proposition \ref{prop: rigidityRP2sysspectralscalar}, we appeal to the rigidity of Corollary \ref{c: RP3volinequality} to obtain the isometry $(\Sigma_t,g_t)\cong(\bR\bP^3,g_{\mathrm{rd}})$.
\end{proof}

Now, we continue following the \emph{Proofs of Theorem \ref{t:mainrp^3} and Theorem \ref{t:systole}} above with \hyperlink{Claim 3}{\textsc{Claim 3}}, \hyperlink{Claim 4}{\textsc{Claim 4}}, and \hyperlink{Claim 5}{\textsc{Claim 5}} replaced by \hyperlink{Claim $4^\prime$}{\textsc{Claim $(3\, \&\, 4)^\prime$}} and \hypertarget{Claim $5^\prime$}{\textsc{Claim $5^\prime$}} to complete the proof.
\end{proof}

\section{Weighted Minimal Slicing and the proof of Theorem \ref{t:nonormain}}\label{s:weightedslicingIntermediatecurvature}
This section is devoted to the proof of Theorem \ref{t:nonormain}. There are two main ingredients: a slicing technique which produces lower dimensional submanifolds satisfying spectral curvature lower bounds, and a geometric area bound for 3-manifolds which satisfy spectral Ricci curvature lower bounds. First, we recall a weighted minimal slicing calculation involving the so-called $k$-intermediate curvature carried out by Brendle--Hirsch--Johne \cite{BrendleHirschJohneAGeneralGeroch} and Chen--Hong \cite{ChenHongHomologicalksystole}.

\begin{prop}\label{prop: IntermediateCurvSlicing}
    Assume $3\leq n\leq 7$. Let $N^3$ be a closed connected oriented 3-manifold and let $(M^n,g)$ be a closed, connected, oriented Riemannian $n$-manifold such that $\mathcal{C}^{(M,g)}_{n-2}\geq\Lambda>0$ which admits a nonzero degree map $f:M\to \bT^{n-3}\times N^3$. Then there exists a sequence of isometric inclusions
    \[
    (\Sigma_3,g_3) \hookrightarrow (\Sigma_4,g_4) \hookrightarrow\cdots \hookrightarrow(\Sigma_k,g_k)\hookrightarrow \cdots\hookrightarrow (\Sigma_{n-1},g_{n-1}) \hookrightarrow (\Sigma_n,g_n)=(M,g)
    \] 
    of closed connected $\Sigma_k$ with nonzero degree maps $f_k:\Sigma_k\to \bT^{k-3}\times N^3$ and positive functions $w_k\in C^{2,\beta}(\Sigma_k)$, $\beta\in(0,1)$ satisfying 
    \[
    -\alpha_k\Delta_{\Sigma_k}w_k + \mathcal{C}^{(\Sigma_k,g_k)}_{k-2}w_k \geq \Lambda w_k>0, \text{ where }\alpha_k=\frac{2(n-k)}{n-k+1}
    \]
    for $k=3,\dots, n$. Moreover, if $\deg f$ is odd, $\Sigma_k$ and $f_k$ may be chosen so that $\deg f_k$ is also odd.
\end{prop}
\begin{proof}
    The proof is an application of \cite[Theorem 2.4 and Lemma 2.5]{ChenHongHomologicalksystole}. We proceed by induction, supposing that, for some $k>3$ we have constructed $(\Sigma_k,g_k)\hookrightarrow \cdots\hookrightarrow (\Sigma_n,g_n)=(M,g)$, $f_k$, and $w_k$ satisfying the desired properties. Let $\theta_k\in H^1(\bT^{k-3}\times N^3;\bZ)$ be the pullback of the generator of $H^1(\bS^1;\bZ)$ under the projection $\bT^{k-3}\times N^3 \to \bS^1$ onto the last factor of the torus. As $\deg f_k \neq 0$, we have that $[\Sigma_k]\frown f_k^*\theta_k\neq 0$. 
    
    Following the proof of \cite[Theorem 2.4]{ChenHongHomologicalksystole}, we find a smooth embedded hypersurface $\widehat{\Sigma}_{k-1}$ with integer weights that minimizes the weighted area functional
    \[
    S\mapsto \int_Sw_k^{\alpha_k}\, dA_{g_k}
    \]
    among representatives of the homology class $[\Sigma_k]\frown f_k^*\theta_k$. 
    Denoting the projection along the $(k-3)^{\text{rd}}$ factor by $\pi_{k-1}:\bT^{k-3}\times N^3 \to \bT^{k-4}\times N^3$, consider the composition $\widehat{f}_{k-1}:=\pi_{k-1}\circ f_k|_{\widehat{\Sigma}_{k-1}}:\widehat{\Sigma}_{k-1}\to \bT^{k-4}\times N^3$. Note that $\deg \widehat{f}_{k-1}=\deg f_k$.
    Choose $\Sigma_{k-1}$ to be a connected component of $\widehat{\Sigma}_{k-1}$ such that $\deg \widehat{f}_{k-1}|_{\Sigma_{k-1}}$ is nonzero. If $\deg f_k$ is odd, then the additivity of degree shows that $\Sigma_{k-1}$ may be chosen so that $\deg \widehat{f}_{k-1}|_{\Sigma_{k-1}}$ is also odd.
    Now, let $g_{k-1}=g_k|_{\Sigma_{k-1}}$ and $f_{k-1}=\widehat{f}_{k-1}|_{\Sigma_{k-1}}$. This data satisfies the hypotheses of \cite[Theorem 2.4]{ChenHongHomologicalksystole}, which allows us to conclude that there exists a positive function $w_{k-1}\in C^\infty(\Sigma_{k-1})$ such that
    \[
    -\alpha_{k-1}\Delta_{\Sigma_{k-1}}w_{k-1} + \mathcal{C}^{(\Sigma_{k-1},g_{k-1})}_{k-3}w_{k-1} \geq \Lambda w_{k-1},
    \]
    finishing the proof.
\end{proof}

\begin{remark}
    For the manifold $(\Sigma_3,g_3)$ in Proposition \ref{prop: IntermediateCurvSlicing}, $\mathcal{C}_1^{(\Sigma_3,g_3)}$ is the smallest eigenvalue of the Ricci tensor at $p\in \Sigma_3$, and so 
    \[
    -\frac{2(n-3)}{n-2}\Delta_{g_3}w_3 + \lambda_{\Ric_{(\Sigma_3,g_3)}} w_3\geq \Lambda w_3>0,
    \]
    holds for some positive function $w_3$. In other words, the bottom slice has positive spectral Ricci curvature.
\end{remark}

Next, we turn our attention to dimension 3, and prove the desired area bound for manifolds satisfying the spectral Ricci curvature lower bound. To this end, recall the following result, which is a standard application of the Hersch Trick.
\begin{lemma}[{\normalfont\cite[Lemma 2]{RossTheSecondVariationofNonorientable}, \cite[p. 481]{MartensMinimaleBlatterzahl}}]\label{lem: Existenceofgoodtestfunction}
    Let $(\Sigma^2,g)$ be a smooth nonorientable closed Riemannian surface and let $\pi:\widetilde{\Sigma}^2\to\Sigma^2$ be the orientable double cover. Let $\widetilde{h}$ be the genus of $\widetilde\Sigma$ and let $I:\widetilde{\Sigma}\to\widetilde{\Sigma}$ be the orientation-reversing, fixed-point-free isometric involution satisfying $\pi\circ I=\pi$. Then there is a branched conformal map $F=(f_1,f_2,f_3):\widetilde\Sigma\to\bS^2\subset\bR^3$ such that $F\circ I=-F$ and
    \[
    \int_{\widetilde{\Sigma}} |\nabla_{\widetilde{\Sigma}} F|^2 dA \leq 8\pi (\widetilde{h} +1).
    \]
\end{lemma}

What follows is the main technical result of the section.

\begin{prop}\label{p:spectralriccinonorientable}
    Assume $\alpha\in[0,2]$. Let $(M^3,g)$ be a closed connected Riemannian manifold. Assume there exists positive function $w\in C^\infty(M)$ such that $-\alpha\Delta w+\lambda_{\Ric} w \geq \Lambda w>0.$ Assume $M$ contains an embedded nonorientable surface.
    If $\Sigma\subset M$ is an embedded nonorientable surface which is a local minimum of the functional $E_{w^{2\alpha}}(S)=\int_S w^{2\alpha}dA$ satisfies
    \[
    |\Sigma|\leq\frac{4\pi}{\Lambda}.
    \]
\end{prop}

\begin{proof}
    First, note that by \cite[Theorem 1]{AntonelliXuNewSpectralBishopGromov}, we have that $M^3$ has a finite fundamental group, and it follows that $M$ is orientable. Indeed, if $M$ were nonorientable then $H_3(M;\bZ)=0$. Combined with the fact that $\chi(M)=0$, we have
    \[
    1-\mathrm{rk}(H_1(M;\bZ)) + \mathrm{rk}(H_2(M;\bZ)) = 0.
    \]
    This implies $\mathrm{rk}(H_1(M;\bZ))\geq 1$ and so $H_1(M;\bZ)$ is infinite; however, $H_1(M;\bZ) \cong \pi_1(M)_{\mathrm{ab}}$ which is a finite group. This is a contradiction, and we conclude that $M$ is orientable. Another preliminary note: the area bound in the special case of $\alpha=0$ is handled by \cite{MarquesNevesRigidityofMinMaxMinimalSpheres}, and from now on we will assume that $\alpha\in(0,2]$.

    Next, fix $\beta\geq0$ and consider the weighted area functional $E_{w^\beta}(S)=\int_S w^\beta \,dA$. Assume for a moment that $\Sigma$ is a local minimum of $E_{w^\beta}$. Later in the argument, we will take $\beta=2\alpha$ and eventually obtain the desired area estimate, but we find it more conceptually clear to work with general $\beta$ for the time being.
    
    Since $\Sigma$ is a nonorientable surface embedded in an orientable manifold, we conclude $\Sigma$ is one-sided. This allows us to consider the orientable double cover $(\widetilde{\Sigma},\widetilde{g})$ as embedded in an associated double cover $\widetilde{M}\to M$ with deck transformation $I$, where $\widetilde{g}$ is the pullback metric. Let $\widetilde{h}$ denote the genus of $\widetilde{\Sigma}$, $\nu$ a unit normal vector field to $\widetilde{\Sigma}$, and write $\nabla,$ $ \Delta$ and $\nabla_{\widetilde{\Sigma}}$, $\Delta_{\widetilde{\Sigma}}$ for the connections and Laplacians on $\widetilde{M}$ and $\widetilde{\Sigma}$, respectively. Consider a function $\varphi$ on $\widetilde{\Sigma}$ satisfying $\varphi\circ I=-\varphi$.
    We compute the second variation of $E_{w^\beta}$ at $\tilde\Sigma$ in the direction of $\phi\nu$ as in the beginning of the proof of Proposition \ref{prop: Stability Inequality} and use $\nabla^2_{\nu\nu}w^\beta=\Delta w^\beta-\Delta_{\widetilde{\Sigma}} w^\beta - H\langle\nabla w^\beta,\nu\rangle$ to see
\begin{align*}
    \int_{\widetilde{\Sigma}}  \big(\varphi^2(\Delta_{\widetilde{\Sigma}} w^\beta-&\Delta w^\beta + H\langle\nabla w^\beta,\nu\rangle) + w^\beta\varphi^2\left( |A|^2+\mathrm{Ric}(\nu,\nu)+H^2\right) \,\big) dA_{\widetilde{g}} \\
    &\leq   \int_{\widetilde{\Sigma}}  w^\beta|\nabla_{\widetilde{\Sigma}} \varphi|^2\,dA_{\widetilde{g}}.
\end{align*}
    Now choose $\varphi=w^{-\frac{\beta}{2}}\psi$ and recall $H=-\frac{\langle \nabla w^\beta ,\nu\rangle }{w^\beta}$ to obtain
\begin{equation}\label{eq: PosSpecRicciStability}
\begin{split}
    \int_{\widetilde{\Sigma}}  \psi^2&\left(|A|^2+\Ric(\nu,\nu)  -\frac{\Delta w^\beta}{w^\beta} \right) \, dA_{\widetilde{g}} \\
    &\leq   \int_{\tilde{\Sigma}}  |\nabla_{\widetilde{\Sigma}} \psi|^2 +\psi\langle \nabla_{\widetilde{\Sigma}} \psi, \nabla_{\widetilde{\Sigma}} \log w^\beta\rangle - \frac{3}{4} \psi^2|\nabla_{\widetilde{\Sigma}} \log w^\beta|^2\,dA_{\widetilde{g}}.
\end{split}
\end{equation}

Now, choose $F=(f_1,f_2,f_3)$ from Lemma \ref{lem: Existenceofgoodtestfunction} and use $f_i$ as test functions in \eqref{eq: PosSpecRicciStability}. Note $\sum_{i=1}^3 f_i^2 =1$ and sum the estimate \eqref{eq: PosSpecRicciStability} applied to $f_i$ to find
\begin{equation}\label{eq: computation1}
    \begin{aligned}
     \int_{\widetilde{\Sigma}}&  |A|^2+\Ric(\nu,\nu)  -\frac{\Delta w^\beta}{w^\beta} + \frac{3}{4} |\nabla_{\widetilde{\Sigma}} \log w^\beta|^2 \, dA_{\widetilde{g}}\\
     &=\sum_{i=1}^3\int_{\widetilde{\Sigma}}  f_i^2\left(|A|^2+\Ric(\nu,\nu)  -\frac{\Delta w^\beta}{w^\beta}  + \frac{3}{4} |\nabla_{\widetilde{\Sigma}} \log w^\beta|^2\, \right) \, dA_{\widetilde{g}} \\
      &\leq  \sum_{i=1}^3 \int_{\widetilde{\Sigma}} |\nabla_{\widetilde{\Sigma}} f_i|^2 +f_i\langle \nabla_{\widetilde{\Sigma}} f_i, \nabla_{\widetilde{\Sigma}} \log w^\beta\rangle\,dA_{\widetilde{g}}\\
      &=\sum_{i=1}^3 \int_{\widetilde{\Sigma}}  |\nabla_{\widetilde{\Sigma}} f_i|^2 +\frac{1}{2}\langle \nabla_{\widetilde{\Sigma}} f^2_i, \nabla_{\widetilde{\Sigma}} \log w^\beta\rangle\, dA_{\widetilde{g}}\\
      &= \int_{\widetilde{\Sigma}}  |\nabla_{\widetilde{\Sigma}} F|^2 \, dA_{\widetilde{g}}\\
      &\leq 8\pi \left(\widetilde{h}+1\right).
\end{aligned}
\end{equation}
We proceed by obtaining a lower bound for the first line \eqref{eq: computation1}.
Recall that, by the Gauss--Codazzi equations, we know that 
\[
|A|^2+\Ric(\nu,\nu) = \Ric(e_1,e_1)+\Ric(e_2,e_2) +H^2 - R_{\widetilde{\Sigma}}.
\]
Now, using the positive spectral Ricci condition and $H=-\frac{\langle \nabla w^\beta ,\nu\rangle }{w^\beta} =-\beta\frac{\langle \nabla w ,\nu\rangle }{w} $, we see
\begin{equation}\label{eq:  computation2}
\begin{aligned}
\int_{\widetilde{\Sigma}}&  2\Lambda + (2\alpha-\beta)\frac{\Delta w}{w} - R_{\widetilde{\Sigma}}  +\frac{1}{\beta} H^2 +\beta\left(1-\frac{\beta}{4}\right) \frac{|\nabla_{\widetilde{\Sigma}} w|^2}{w^2} \, dA_{\widetilde{g}}\\
&=\int_{\widetilde{\Sigma}}  2\Lambda + (2\alpha-\beta)\frac{\Delta w}{w}+H^2 - R_{\widetilde{\Sigma}}  -\left(1-\frac{1}{\beta}\right)H^2 +\beta\left(1-\frac{\beta}{4}\right) \frac{|\nabla_{\widetilde{\Sigma}} w|^2}{w^2} \, dA_{\widetilde{g}}\\
    &=\int_{\widetilde{\Sigma}}  2\Lambda + (2\alpha-\beta)\frac{\Delta w}{w}+H^2 - R_{\widetilde{\Sigma}}  -\beta(\beta-1)\frac{\langle\nabla w,\nu\rangle^2}{w^2} +\beta\left(1-\frac{\beta}{4}\right) \frac{|\nabla_{\widetilde{\Sigma}} w|^2}{w^2} \, dA_{\widetilde{g}}\\
    &=\int_{\widetilde{\Sigma}}  2\Lambda + (2\alpha-\beta)\frac{\Delta w}{w}+H^2 - R_{\widetilde{\Sigma}}  -\beta(\beta-1)\frac{|\nabla w|^2}{w^2} +\frac{3}{4} |\nabla_{\widetilde{\Sigma}} \log w^\beta|^2 \, dA_{\widetilde{g}}\\
      &\leq\int_{\widetilde{\Sigma}}  \Ric(e_1,e_1)+\Ric(e_2,e_2) +H^2 - R_{\widetilde{\Sigma}}  -\frac{\Delta w^\beta}{w^\beta} +\frac{3}{4} |\nabla_{\widetilde{\Sigma}} \log w^\beta|^2 \, dA_{\widetilde{g}}\\
     &=\int_{\widetilde{\Sigma}}  |A|^2+\Ric(\nu,\nu)  -\frac{\Delta w^\beta}{w^\beta} +\frac{3}{4} |\nabla_{\widetilde{\Sigma}} \log w^\beta|^2 \, dA_{\widetilde{g}}.
\end{aligned}
\end{equation}
At this point we notice that the choice $\beta=2\alpha$ kills the coefficient of $\Delta w$ in the above expression. Finally, recall $\alpha\in(0,2]$, apply Gauss--Bonnet, and combine \eqref{eq: computation1} with \eqref{eq:  computation2} to see
\[
2\Lambda|\tilde{\Sigma}| - 8\pi(1-\widetilde{h}) \leq 8\pi(\widetilde{h}+1).
\]
The inequality $|\Sigma|\leq \frac{4\pi}{\Lambda}$ follows.
\end{proof}

With the above results in place, Theorem \ref{t:nonormain} follows quickly. 
\begin{proof}[Proof of Theorem \ref{t:nonormain}]
    By Proposition \ref{prop: IntermediateCurvSlicing}, there exists an isometrically embedded 3-manifold $\Sigma_3$ with an odd degree map $f_3:\Sigma_3\to N^3$ and a positive function $w_3\in C^\infty(\Sigma_3)$ satisfying 
    \[
    -\frac{2(n-3)}{n-2}\Delta_{\Sigma_3}w_3 + \lambda_{\Ric_{(\Sigma_3,g_3)}}w_3 \geq \Lambda w_3>0.
    \]
    Note that $\frac{2(n-3)}{n-2}\in[0,2]$ for $3\leq n\leq 7$.

    We will now show that $\Sigma_3$ has an embedded nonorientable surface. Since $f_3$ is an odd degree map and $H^1(N;\bZ_2)\neq 0$, we conclude that $H_2(\Sigma_3; \bZ_2)\neq 0$. Now, any non-trivial element $x\in H_2(\Sigma_3; \bZ_2)$ is represented by a nonorientable embedded surface.
    To see this, first note that $\pi_1(\Sigma_3)$ is finite by the diameter estimate \cite[Theorem 1]{AntonelliXuNewSpectralBishopGromov}. Now, using Poincar\'e duality and the universal coefficient theorem, we see
    \[
    0=\mathrm{Hom}(H_1(\Sigma_3;\bZ),\bZ)= H^1(\Sigma_3;\bZ) = H_2(\Sigma_3;\bZ).
    \]
   Thus, any surface that represents a nontrivial class in $H_2(\Sigma_3;\bZ_2)$ is nonorientable. Now take $x\in H_2(\Sigma_3;\mathbb{Z}_2)$ so that $(f_3)_*x\neq0$, the existence of which follows from the degree of $f_3$. Now find a minimizer $\Sigma'\subset \Sigma_3$ of the weighted area functional $E_{w^{2\alpha}}$ in the homology class $x$ and note that at least one component $\Sigma^*\subset\Sigma'$ has the property that $(f_3)_*[\Sigma^*]\neq0\in H_2(N;\mathbb{Z}_2)$. Since the composition $\Sigma_3\to M\to N$ agrees with $f_3$, the inclusion $\Sigma^*\to M$ is homologically nontrivial. It follows that $(\Sigma_3,g_3)$ and $\Sigma^*$ satisfy the hypothesis of Proposition \ref{p:spectralriccinonorientable}, and so we may conclude
    \[
     \widetilde{\mathscr{A}}(M,g)\leq|\Sigma^*|\leq \frac{4\pi}{\Lambda}.
    \]
\end{proof}

\appendix
\section{A topological lemma} \label{s:appendix}

\begin{lemma}\label{lem: topologicallemma}
     If $\Sigma\subset S^1\times \mathbb{R}\bP^3$ is an embedded spherical spaceform which represents $[\{*\}\times\bR\bP^3]$, then $\Sigma$ is diffeomorphic to $\mathbb{R}\bP^3$.
\end{lemma}

\begin{proof}
Let $\Gamma\subset SO(4)$ be the finite group so that $\Sigma=S^3/\Gamma$. It suffices to show that $\Gamma$ is isomorphic to $\mathbb{Z}_2$. We require some preliminary observations before getting to the heart of the issue. Since $\Sigma$ is Poincar{\'e} dual to $S^1$, the inclusion $\Sigma\to M^4=S^1\times\bR\bP^3$ lifts to an embedding into the cover $\mathbb{R}\times \bR\bP^3$, the image of which we will denote by $\Sigma'$. 

Notice that $[\Sigma']=[\bR\bP^3]\in H_3(\mathbb{R}\times \bR\bP^3;\mathbb{Z})$, and so $\pi_1(\Sigma')$ surjects onto $\pi_1(\bR\bP^3)$ -- if this inclusion were instead trivial, then the projection of $\Sigma'$ to $\bR\bP^3$ would be even degree. This ensures that the preimage $\widetilde{\Sigma}$ of $\Sigma'$ under the 2-fold cover $\mathbb{R}\times S^3\to\mathbb{R}\times \bR\bP^3$ is a nontrivial cover $\widetilde{\Sigma}\to \Sigma'$. Note that $\widetilde\Sigma$ is a spherical space form as well. Since $\widetilde\Sigma$ is compact, we may cap the ends of $\mathbb{R}\times S^3$ to obtain a smooth embedding of $\widetilde{\Sigma}$ into $S^4$. A result of Crisp-Hillman \cite{CrispHillman} implies that $\widetilde{\Sigma}$ is diffeomorphic to either $S^3/Q_8$ where $Q_8$ is the quaternion group or $S^3$ itself. In the latter case we are done, so let us assume $\widetilde{\Sigma}\cong S^3/Q_8$. 

Now we may consider the two connected sets $A,B\subset S^4$ bounded by $\widetilde{\Sigma}$. The key point is that the involutive deck transformation $\mathbb{R}\times S^3\to\mathbb{R}\times S^3$ extends to an involution $\tau: S^4\to S^4$ which maps $A$ to $A$ and $B$ to $B$. By Mayer-Vietoris, 
\[
H_1(A;\mathbb{Z})\oplus H_1(B;\mathbb{Z})\cong H_1(\widetilde{\Sigma};\mathbb{Z})\cong Q_8^{ab}\cong \mathbb{Z}_2\oplus\mathbb{Z}_2.
\]
We claim that $H_1(A;\mathbb{Z})$ and $H_1(B;\mathbb{Z})$ are both isomorphic to $\mathbb{Z}_2$. For sake of contradiction, assume that $H_1(A;\mathbb{Z})$ is trivial. Then, by combining Poincar{\'e} duality for manifolds with boundary and the universal coefficients theorem,
\[
H_2(A,\widetilde{\Sigma};\mathbb{Z})
\cong H^2(A;\mathbb{Z})
\cong \mathrm{Ext}(H_1(A;\mathbb{Z}),\mathbb{Z})\oplus\mathrm{Hom}(H_2(A;\mathbb{Z}),\mathbb{Z})=0
\]
where in the last equation we have used the fact that $H_2(A;\mathbb{Z})$ is trivial, which can be seen by Mayer-Vietoris $0\to H_2(A;\mathbb{Z})\oplus H_2(B;\mathbb{Z})\to0$. Having established the triviality of $H_2(A,\widetilde{\Sigma};\mathbb{Z})$, the long exact sequence of $(A,\widetilde{\Sigma})$ becomes
\[
H_2(A,\widetilde{\Sigma};\mathbb{Z})=0\to H_1(\widetilde{\Sigma};\mathbb{Z})\to 0=H_1(A;\mathbb{Z})
\]
implying that $H_1(\widetilde{\Sigma};\mathbb{Z})$ is trivial, yielding the desired contradiction. It follows that $H_1(A;\mathbb{Z})\cong \mathbb{Z}_2$.

Now consider the action of $\tau_*$ on $H_1(\widetilde{\Sigma};\mathbb{Z})\cong H_1(A;\mathbb{Z})\oplus H_1(B;\mathbb{Z})$. Since $\tau$ preserves $A$ and $B$, $\tau_*$ splits as the identity.
However, we will see that this cannot be the case. 

The only nontrivial $\mathbb{Z}_2$-quotient of $S^3/Q_8$ is $S^3/Q_8\to S^3/Q_{16}$, where
\[
Q_{16}=\langle x,y\;\vert\; x^4=y^2, yxy^{-1}=x^{-1}\rangle
\]
and $Q_8\subset Q_{16}$ is generated by $a=x^2$ and $b=y$. The fact that $Q_{16}$ is the only spherical space form group of order $16$ which contains $Q_8$ can be deduced from the classification of spherical space forms, after ruling out $\mathbb{Z}_{16}$ and $Q_8\times\mathbb{Z}_2$.  In particular, the deck transformation acts on $\pi_1\widetilde{\Sigma}=Q_8$ by conjugation by $x$. Evidently, $a$ is fixed and $b$ gets sent to $ba^{-1}$. Since the commutator subgroup of $Q_8$ is generated by $a^2$, the abelianization $\mathbb{Z}_2\oplus\mathbb{Z}_2$ is generated by the image of $a$ and $b$. It follows that, in the basis $\{[a],[b]\}$, that $\tau_*:\mathbb{Z}_2\oplus \mathbb{Z}_2\to \mathbb{Z}_2\oplus \mathbb{Z}_2$ is not the identity,
\[
\tau_*=\left[\begin{array}{cc}
     1& 1 \\
     0& 1
\end{array}\right],
\]
revealing the contradiction and finishing the proof.
\end{proof}

\printbibliography

@article {CrispHillman,
    AUTHOR = {Crisp, J. S. and Hillman, J. A.},
     TITLE = {Embedding {S}eifert fibred {$3$}-manifolds and {${\rm
              Sol}^3$}-manifolds in {$4$}-space},
   JOURNAL = {Proc. London Math. Soc. (3)},
  FJOURNAL = {Proceedings of the London Mathematical Society. Third Series},
    VOLUME = {76},
      YEAR = {1998},
    NUMBER = {3},
     PAGES = {685--710},
      ISSN = {0024-6115,1460-244X},
   MRCLASS = {57N35 (57N10 57N13)},
  MRNUMBER = {1620508},
MRREVIEWER = {Charles\ Livingston},
       DOI = {10.1112/S0024611598000379},
       URL = {https://doi.org/10.1112/S0024611598000379},
}

@article {GromovLawsonPositiveScalarDirac,
    AUTHOR = {Gromov, Mikhael and Lawson, Jr., H. Blaine},
     TITLE = {Positive scalar curvature and the {D}irac operator on complete
              {R}iemannian manifolds},
   JOURNAL = {Inst. Hautes \'Etudes Sci. Publ. Math.},
  FJOURNAL = {Institut des Hautes \'Etudes Scientifiques. Publications
              Math\'ematiques},
    NUMBER = {58},
      YEAR = {1983},
     PAGES = {83--196},
      ISSN = {0073-8301,1618-1913},
   MRCLASS = {58G10 (53C20 57N10 57R99)},
  MRNUMBER = {720933},
MRREVIEWER = {Howard\ D.\ Rees},
       URL = {http://www.numdam.org/item?id=PMIHES_1983__58__83_0},
}

@article {SchoenYauTheExistanceofaBlackhole,
    AUTHOR = {Schoen, Richard and Yau, S. T.},
     TITLE = {The existence of a black hole due to condensation of matter},
   JOURNAL = {Comm. Math. Phys.},
  FJOURNAL = {Communications in Mathematical Physics},
    VOLUME = {90},
      YEAR = {1983},
    NUMBER = {4},
     PAGES = {575--579},
      ISSN = {0010-3616,1432-0916},
   MRCLASS = {83C05 (53C80 58G25)},
  MRNUMBER = {719436},
MRREVIEWER = {J.\ L.\ Kazdan},
       URL = {http://projecteuclid.org/euclid.cmp/1103940419},
}

@article {BrayBrendleEichmairNevesAreaMinimizingProjectivePlanes,
    AUTHOR = {Bray, H. and Brendle, S. and Eichmair, M. and Neves, A.},
     TITLE = {Area-minimizing projective planes in 3-manifolds},
   JOURNAL = {Comm. Pure Appl. Math.},
  FJOURNAL = {Communications on Pure and Applied Mathematics},
    VOLUME = {63},
      YEAR = {2010},
    NUMBER = {9},
     PAGES = {1237--1247},
      ISSN = {0010-3640,1097-0312},
   MRCLASS = {53C42 (53C20)},
  MRNUMBER = {2675487},
MRREVIEWER = {St\'ephane\ Sabourau},
       DOI = {10.1002/cpa.20319},
       URL = {https://doi.org/10.1002/cpa.20319},
}

@article {MeeksSimonYauEmbeddedMinimalSurfaces,
    AUTHOR = {Meeks, III, William and Simon, Leon and Yau, Shing Tung},
     TITLE = {Embedded minimal surfaces, exotic spheres, and manifolds with
              positive {R}icci curvature},
   JOURNAL = {Ann. of Math. (2)},
  FJOURNAL = {Annals of Mathematics. Second Series},
    VOLUME = {116},
      YEAR = {1982},
    NUMBER = {3},
     PAGES = {621--659},
      ISSN = {0003-486X},
   MRCLASS = {53C42 (49F10 53A10)},
  MRNUMBER = {678484},
MRREVIEWER = {Jo\~ao\ Lucas Marques Barbosa},
       DOI = {10.2307/2007026},
       URL = {https://doi.org/10.2307/2007026},
}

@article {CaoFirstEigenvaluesofGeometricOperators,
    AUTHOR = {Cao, Xiaodong},
     TITLE = {First eigenvalues of geometric operators under the {R}icci
              flow},
   JOURNAL = {Proc. Amer. Math. Soc.},
  FJOURNAL = {Proceedings of the American Mathematical Society},
    VOLUME = {136},
      YEAR = {2008},
    NUMBER = {11},
     PAGES = {4075--4078},
      ISSN = {0002-9939,1088-6826},
   MRCLASS = {53C44},
  MRNUMBER = {2425749},
MRREVIEWER = {Christine\ Guenther},
       DOI = {10.1090/S0002-9939-08-09533-6},
       URL = {https://doi.org/10.1090/S0002-9939-08-09533-6},
}

@article {ShenYeOnStableMinimalBiRicci,
    AUTHOR = {Shen, Ying and Ye, Rugang},
     TITLE = {On stable minimal surfaces in manifolds of positive bi-{R}icci
              curvatures},
   JOURNAL = {Duke Math. J.},
  FJOURNAL = {Duke Mathematical Journal},
    VOLUME = {85},
      YEAR = {1996},
    NUMBER = {1},
     PAGES = {109--116},
      ISSN = {0012-7094,1547-7398},
   MRCLASS = {53C42 (53C21)},
  MRNUMBER = {1412440},
MRREVIEWER = {Shun\ Hui\ Zhu},
       DOI = {10.1215/S0012-7094-96-08505-1},
       URL = {https://doi.org/10.1215/S0012-7094-96-08505-1},
}

@misc{ShenYeOnGeometryandTopologyBiRicci,
      title={On the geometry and topology of manifolds of positive bi-Ricci curvature}, 
      author={Ying Shen and Rugang Ye},
      year={1997},
      eprint={dg-ga/9708014},
      archivePrefix={arXiv},
      primaryClass={dg-ga},
      url={https://arxiv.org/abs/dg-ga/9708014}, 
}

@misc{AntonelliXuNewSpectralBishopGromov,
      title={New spectral Bishop-Gromov and Bonnet-Myers theorems and applications to isoperimetry}, 
      author={Gioacchino Antonelli and Kai Xu},
      year={2026},
      eprint={2405.08918},
      archivePrefix={arXiv},
      primaryClass={math.DG},
      url={https://arxiv.org/abs/2405.08918}, 
}

@misc{PerelmanRicciFlowwithSurgery,
      title={Ricci flow with surgery on three-manifolds}, 
      author={Grigori Perelman},
      year={2003},
      eprint={math/0303109},
      archivePrefix={arXiv},
      primaryClass={math.DG},
      url={https://arxiv.org/abs/math/0303109},
}

@misc{PerelmanEntropyformula,
      title={The entropy formula for the Ricci flow and its geometric applications}, 
      author={Grisha Perelman},
      year={2002},
      eprint={math/0211159},
      archivePrefix={arXiv},
      primaryClass={math.DG},
      url={https://arxiv.org/abs/math/0211159}, 
}

@misc{PerelmanFiniteExtinction,
      title={Finite extinction time for the solutions to the Ricci flow on certain three-manifolds}, 
      author={Grisha Perelman},
      year={2003},
      eprint={math/0307245},
      archivePrefix={arXiv},
      primaryClass={math.DG},
      url={https://arxiv.org/abs/math/0307245}, 
}

@article {MarquesNevesRigidityofMinMaxMinimalSpheres,
    AUTHOR = {Marques, Fernando C. and Neves, Andr\'e},
     TITLE = {Rigidity of min-max minimal spheres in three-manifolds},
   JOURNAL = {Duke Math. J.},
  FJOURNAL = {Duke Mathematical Journal},
    VOLUME = {161},
      YEAR = {2012},
    NUMBER = {14},
     PAGES = {2725--2752},
      ISSN = {0012-7094,1547-7398},
   MRCLASS = {53C24 (53C42)},
  MRNUMBER = {2993139},
MRREVIEWER = {Jianquan\ Ge},
       DOI = {10.1215/00127094-1813410},
       URL = {https://doi.org/10.1215/00127094-1813410},
}

@article {RossTheSecondVariationofNonorientable,
    AUTHOR = {Ross, Marty},
     TITLE = {The second variation of nonorientable minimal submanifolds},
   JOURNAL = {Trans. Amer. Math. Soc.},
  FJOURNAL = {Transactions of the American Mathematical Society},
    VOLUME = {349},
      YEAR = {1997},
    NUMBER = {8},
     PAGES = {3093--3104},
      ISSN = {0002-9947,1088-6850},
   MRCLASS = {58E12 (53A10 53C42)},
  MRNUMBER = {1422909},
MRREVIEWER = {Ricardo\ Sa Earp},
       DOI = {10.1090/S0002-9947-97-01936-3},
       URL = {https://doi.org/10.1090/S0002-9947-97-01936-3},
}

@article {MartensMinimaleBlatterzahl,
    AUTHOR = {Martens, G.},
     TITLE = {Minimale {B}l\"atterzahl bei \"Uberlagerungen {K}leinscher
              {F}l\"achen \"uber der projektiven {E}bene},
   JOURNAL = {Arch. Math. (Basel)},
  FJOURNAL = {Archiv der Mathematik},
    VOLUME = {30},
      YEAR = {1978},
    NUMBER = {5},
     PAGES = {481--486},
      ISSN = {0003-889X,1420-8938},
   MRCLASS = {14H15 (30A90)},
  MRNUMBER = {498585},
MRREVIEWER = {Helmut\ K\"oditz},
       DOI = {10.1007/BF01226089},
       URL = {https://doi.org/10.1007/BF01226089},
}

@article {BrayBrendleNevesRigidityofAreaMinSpheres,
    AUTHOR = {Bray, Hubert and Brendle, Simon and Neves, Andre},
     TITLE = {Rigidity of area-minimizing two-spheres in three-manifolds},
   JOURNAL = {Comm. Anal. Geom.},
  FJOURNAL = {Communications in Analysis and Geometry},
    VOLUME = {18},
      YEAR = {2010},
    NUMBER = {4},
     PAGES = {821--830},
      ISSN = {1019-8385,1944-9992},
   MRCLASS = {53C24 (53C42)},
  MRNUMBER = {2765731},
MRREVIEWER = {Vincent\ Minerbe},
       DOI = {10.4310/CAG.2010.v18.n4.a6},
       URL = {https://doi.org/10.4310/CAG.2010.v18.n4.a6},
}

@article {ZhuRigidityofAreaMinSpheres,
    AUTHOR = {Zhu, Jintian},
     TITLE = {Rigidity of area-minimizing {$2$}-spheres in {$n$}-manifolds
              with positive scalar curvature},
   JOURNAL = {Proc. Amer. Math. Soc.},
  FJOURNAL = {Proceedings of the American Mathematical Society},
    VOLUME = {148},
      YEAR = {2020},
    NUMBER = {8},
     PAGES = {3479--3489},
      ISSN = {0002-9939,1088-6826},
   MRCLASS = {53C24 (53C42)},
  MRNUMBER = {4108854},
MRREVIEWER = {Otis\ Chodosh},
       DOI = {10.1090/proc/15033},
       URL = {https://doi.org/10.1090/proc/15033},
}

@article {BrendleHirschJohneAGeneralGeroch,
    AUTHOR = {Brendle, Simon and Hirsch, Sven and Johne, Florian},
     TITLE = {A generalization of {G}eroch's conjecture},
   JOURNAL = {Comm. Pure Appl. Math.},
  FJOURNAL = {Communications on Pure and Applied Mathematics},
    VOLUME = {77},
      YEAR = {2024},
    NUMBER = {1},
     PAGES = {441--456},
      ISSN = {0010-3640,1097-0312},
   MRCLASS = {53C21 (53C20)},
  MRNUMBER = {4666629},
MRREVIEWER = {XiaoLe\ Su},
       DOI = {10.1002/cpa.22137},
       URL = {https://doi.org/10.1002/cpa.22137},
}

@misc{ChenHongHomologicalksystole,
      title={Homological $k$-systole in $n$-manifolds with positive intermediate curvature}, 
      author={Jingche Chen and Han Hong},
      year={2026},
      eprint={2601.12461},
      archivePrefix={arXiv},
      primaryClass={math.DG},
      url={https://arxiv.org/abs/2601.12461}, 
}

@article {SchoenYauExistenceIncompressibleMinimalSurf,
    AUTHOR = {Schoen, R. and Yau, Shing Tung},
     TITLE = {Existence of incompressible minimal surfaces and the topology
              of three-dimensional manifolds with nonnegative scalar
              curvature},
   JOURNAL = {Ann. of Math. (2)},
  FJOURNAL = {Annals of Mathematics. Second Series},
    VOLUME = {110},
      YEAR = {1979},
    NUMBER = {1},
     PAGES = {127--142},
      ISSN = {0003-486X},
   MRCLASS = {58E12 (49F10 53C42)},
  MRNUMBER = {541332},
MRREVIEWER = {Jonathan\ Sacks},
       DOI = {10.2307/1971247},
       URL = {https://doi.org/10.2307/1971247},
}

@article {ChuLeeZhuHomologicalnsystole,
    AUTHOR = {Chu, Jianchun and Lee, Man-Chun and Zhu, Jintian},
     TITLE = {Homological {$n$}-systole in {$(n + 1)$}-manifolds and
              bi-{R}icci curvature},
   JOURNAL = {Adv. Math.},
  FJOURNAL = {Advances in Mathematics},
    VOLUME = {467},
      YEAR = {2025},
     PAGES = {Paper No. 110187, 26},
      ISSN = {0001-8708,1090-2082},
   MRCLASS = {53C21 (53C24 53C42)},
  MRNUMBER = {4873655},
MRREVIEWER = {Victor\ Bangert},
       DOI = {10.1016/j.aim.2025.110187},
       URL = {https://doi.org/10.1016/j.aim.2025.110187},
}

@book {BredonTopologyGeometry,
    AUTHOR = {Bredon, Glen E.},
     TITLE = {Topology and geometry},
    SERIES = {Graduate Texts in Mathematics},
    VOLUME = {139},
 PUBLISHER = {Springer-Verlag, New York},
      YEAR = {1993},
     PAGES = {xiv+557},
      ISBN = {0-387-97926-3},
   MRCLASS = {55-01 (54-01 57-01)},
  MRNUMBER = {1224675},
MRREVIEWER = {Donald\ W.\ Kahn},
       DOI = {10.1007/978-1-4757-6848-0},
       URL = {https://doi.org/10.1007/978-1-4757-6848-0},
}

@phdthesis{MaUrysohnWidth,
 author      = {Ma, Junyu},
  title       = {Urysohn Width and Macroscope Volume Growth for Low Dimensional Manifolds with Positive Curvatures},
  type        = {Ph.D. thesis},
  school = {University of Pennsylvania},
  year       = {2025},
  url         = {https://repository.upenn.edu/entities/publication/a0210178-f3d7-4a25-a37a-e1f28d3c54bf}
}

@article {PuInequality,
    AUTHOR = {Pu, P. M.},
     TITLE = {Some inequalities in certain nonorientable {R}iemannian
              manifolds},
   JOURNAL = {Pacific J. Math.},
  FJOURNAL = {Pacific Journal of Mathematics},
    VOLUME = {2},
      YEAR = {1952},
     PAGES = {55--71},
      ISSN = {0030-8730,1945-5844},
   MRCLASS = {53.0X},
  MRNUMBER = {48886},
MRREVIEWER = {A.\ Lichnerowicz},
       URL = {http://projecteuclid.org/euclid.pjm/1103051942},
}

@article {ShastriZvengrowskiTypeof3manifold,
    AUTHOR = {Shastri, A. R. and Zvengrowski, P.},
     TITLE = {Type of {$3$}-manifolds and addition of relativistic kinks},
   JOURNAL = {Rev. Math. Phys.},
  FJOURNAL = {Reviews in Mathematical Physics. A Journal for Both Review and
              Original Research Papers in the Field of Mathematical Physics},
    VOLUME = {3},
      YEAR = {1991},
    NUMBER = {4},
     PAGES = {467--478},
      ISSN = {0129-055X,1793-6659},
   MRCLASS = {57N10 (83C99)},
  MRNUMBER = {1142319},
MRREVIEWER = {Laurence\ R.\ Taylor},
       DOI = {10.1142/S0129055X91000163},
       URL = {https://doi.org/10.1142/S0129055X91000163},
}

\end{document}